\documentclass[11pt]{article}
\usepackage[T1]{fontenc}
\usepackage[utf8]{inputenc}
\usepackage{lmodern}
\usepackage{amsmath, amssymb, amsthm}
\usepackage{geometry}
\usepackage{enumitem}
\usepackage[hidelinks]{hyperref}
\usepackage{cite}
\usepackage{aliascnt}
\usepackage[capitalise, noabbrev]{cleveref}

\newcommand{\Hn}{\mathbb{H}^n}
\newcommand{\R}{\mathbb{R}}
\newcommand{\N}{\mathbb{N}}
\newcommand{\cL}{\mathcal{L}^{2n+1}}
\newcommand{\leb}[1]{|#1|}
\newcommand{\eps}{\varepsilon}
\newcommand{\w}{\mathbf{w}}
\newcommand{\res}{\mathop{\llcorner}}
\newcommand{\weakto}{\rightharpoonup}
\newcommand{\Geo}{\mathrm{Geo}}
\DeclareMathOperator{\divH}{div_{\mathit{H}}}
\DeclareMathOperator{\dist}{dist}
\DeclareMathOperator{\diam}{diam}
\DeclareMathOperator{\spt}{spt}
\DeclareMathOperator{\pr}{pr}

\newtheorem{theorem}{Theorem}[section]
\newaliascnt{proposition}{theorem}
\newtheorem{proposition}[proposition]{Proposition}
\aliascntresetthe{proposition}
\newaliascnt{lemma}{theorem}
\newtheorem{lemma}[lemma]{Lemma}
\aliascntresetthe{lemma}
\newaliascnt{corollary}{theorem}
\newtheorem{corollary}[corollary]{Corollary}
\aliascntresetthe{corollary}
\theoremstyle{definition}
\newaliascnt{definition}{theorem}
\newtheorem{definition}[definition]{Definition}
\aliascntresetthe{definition}
\newaliascnt{remark}{theorem}
\newtheorem{remark}[remark]{Remark}
\aliascntresetthe{remark}
\numberwithin{equation}{section}

\crefformat{equation}{#2(#1)#3}
\crefmultiformat{equation}{#2(#1)#3}{ and #2(#1)#3}{, #2(#1)#3}{ and #2(#1)#3}
\crefrangeformat{equation}{#3(#1)#4--#5(#2)#6}
\crefformat{enumi}{#2#1#3}
\crefmultiformat{enumi}{#2#1#3}{ and #2#1#3}{, #2#1#3}{ and #2#1#3}
\crefrangeformat{enumi}{#3#1#4--#5#2#6}
\Crefformat{equation}{Equation~#2(#1)#3}
\Crefformat{enumi}{#2#1#3}

\title{The secondary variational problem and the transport density\\ for the distance cost in the Heisenberg group}
\author{Michele Circelli\\ \small\href{mailto:michele.circelli@outlook.com}{\texttt{michele.circelli@outlook.com}}}
\date{}

\begin{document}
\maketitle

\begin{abstract}
\noindent
We consider the Monge--Kantorovich problem in the Heisenberg group $\Hn$, with cost equal to the sub-Riemannian distance, for marginals with compact support. If one of the marginals is absolutely continuous, we prove that among all optimal plans there is exactly one that minimises the integral of the squared distance, that the horizontal transport density does not depend on the optimal plan, and that the Beckmann problem with the total variation norm has a unique solution. If the first marginal is absolutely continuous, we also prove that the plan which minimises the integral of the squared distance is induced by a map. Finally, if both marginals have densities in $L^p$, $1\le p\le\infty$, then so does the transport density. The proofs do not use any disintegration of measures. Their common ingredient is that the points from which two different transport rays start form a negligible set, which follows from the non-branching property and from the measure contraction property of $\Hn$.
\end{abstract}



\setcounter{tocdepth}{2}
\tableofcontents

\section{Introduction}\label{sec:intro}

Let $\mu,\nu$ be Borel probability measures with compact support in the Heisenberg group $\Hn$, endowed with its sub-Riemannian distance $d$, and let $\Pi(\mu,\nu)$ be the set of the transport plans between them, that is, of the Borel probability measures on $\Hn\times\Hn$ with first marginal $\mu$ and second marginal $\nu$. We study the Monge--Kantorovich problem
\begin{equation}\label{eq:MK}
    m:=\min_{\gamma\in\Pi(\mu,\nu)}\int d(x,y)\,d\gamma(x,y),
\end{equation}
and we denote by $\Pi_1(\mu,\nu)$ the set of its solutions, which we call \emph{optimal plans}. In general $\Pi_1(\mu,\nu)$ contains more than one plan. A natural way to select one, which goes back to \cite[Section 7]{Ambrosio2}, is the secondary variational problem
\begin{equation}\label{eq:secondary}
    \min_{\gamma\in\Pi_1(\mu,\nu)}\int d(x,y)^2\,d\gamma(x,y),
\end{equation}
whose set of solutions is denoted by $\Pi_2(\mu,\nu)$. A plan $\gamma\in\Pi(\mu,\nu)$ is \emph{induced by a map} if $\gamma=(\mathrm{id}\times T)_\#\mu$ for some Borel map $T:\Hn\to\Hn$, where $(\mathrm{id}\times T)(x)=(x,T(x))$. If moreover $\gamma\in\Pi_1(\mu,\nu)$, the map $T$ is called \emph{optimal}; the same terminology is used for other costs.

In $\R^n$ the optimal plans move the mass along segments, called transport rays (the definition in $\Hn$ is given below). If $\mu$ is absolutely continuous, the analogue of \cref{eq:secondary} has a unique solution, and this solution is induced by a map which is \emph{monotone along transport rays}, that is, which does not reverse the order of the points of a ray. This was proved by Ambrosio and Pratelli \cite[Theorem 7.2 and the proof of Theorem 6.1]{Ambrosio2} for norms which satisfy suitable assumptions of regularity and uniform convexity, and by Champion and De Pascale \cite[Proposition 3.2 and Theorem 6.1]{ChampionDePascale1} for strictly convex norms, when the square of the Euclidean distance is minimised in the secondary problem. For optimal maps which are monotone along transport rays see also \cite{Ambrosio3, Feldman2}.

Similar results are known on manifolds. On a compact manifold with a Finsler distance $c$, if $\mu$ is absolutely continuous, the plan which minimises $\int c^2\,d\gamma$ among the optimal plans for the cost $c$ is unique and induced by a map, see \cite[Theorem 3]{BernardBuffoni}. On a complete Riemannian manifold with distance $d$ the same holds if the secondary cost is $\sqrt{1+d^2}$, see \cite[Theorem 1.1]{FigalliMonge}. If both marginals are absolutely continuous, the uniqueness of the optimal map which is monotone along transport rays was proved in \cite[Theorem 28]{Feldman}, without a secondary problem.

In $\Hn$, if $\mu$ is absolutely continuous, the existence of an optimal map was proved by De Pascale and Rigot \cite[Theorem 1.1]{DePascale2}; for non-branching spaces with the measure contraction property see also \cite[Corollary 9.6]{Cavalletti3}, and for complete ideal sub-Riemannian manifolds and complete step-two structures see the preprints \cite[Corollary 7.7]{BerryRays} and \cite[Corollary 1.2]{BerryStepTwo}. More precisely, by \cite[Theorem 8.1]{DePascale2} the elements of $\Pi_2(\mu,\nu)$ that arise as limits of a suitable variational approximation are induced by maps. Whether this is true for every element of $\Pi_2(\mu,\nu)$, and hence whether $\Pi_2(\mu,\nu)$ is a singleton, was left open, see \cite{circelli2023transport}.

The proof of \cite[Theorem 6.1]{ChampionDePascale1}, which shows that in $\R^n$, for a strictly convex norm and an absolutely continuous $\mu$, every solution of the analogue of \cref{eq:secondary} is induced by a map, cannot be repeated directly in $\Hn$. To explain the reason we recall some terminology; geodesics, the horizontal gradient $\nabla_H$ and the norm $|\cdot|_H$ are defined in \cref{sec:prelim}. A Kantorovich potential is a function $u$ which is 1-Lipschitz with respect to the distance and satisfies $\int u\,d(\mu-\nu)=m$. If $u(x)-u(y)=d(x,y)$, we say that $y$ is a target of $x$, and a geodesic from $x$ to a target $y\ne x$ is called a transport ray. We do not require, as is often done, that a transport ray is maximal, or that its endpoints belong to the supports of $\mu$ and $\nu$. Hence every non-trivial arc of a transport ray is a transport ray, and a target of $x$ is not necessarily a point of the support of $\nu$. A non-trivial curve, possibly unbounded, is called a maximal transport ray if all its non-trivial compact arcs are transport rays and it is not contained in a larger curve with this property. Two rays which start from the same point are regarded as different if neither of them is contained in the other. For a strictly convex norm in $\R^n$, if $u$ is differentiable at $x$, its gradient determines the direction of the transport rays that start from $x$, and hence there are no two different ones. This fact is used in the proof of \cite[Proposition 5.2]{ChampionDePascale1}, on which the proof of \cite[Theorem 6.1]{ChampionDePascale1} is based. In $\Hn$ the potential $u$ has a horizontal gradient $\nabla_Hu(x)$ at almost every point $x$, by Pansu's theorem \cite[Th\'{e}or\`{e}me 2]{Pansu}. If a ray starts from such a point $x$, then its unit initial velocity is $-\nabla_Hu(x)$, as one sees by differentiating $u$ along the ray, because $|\nabla_Hu(x)|_H\le1$. However, infinitely many geodesics have the same initial velocity, so that $\nabla_Hu(x)$ does not determine the ray. In \cref{rem:pansu} we give an example of a 1-Lipschitz function which is Pansu-differentiable at a point from which two different rays start.

To the best of our knowledge, for an absolutely continuous $\mu$ the question whether $\Pi_2(\mu,\nu)$ is a singleton has not been settled in $\Hn$, and our first result answers it. We write $\cL$ for the Lebesgue measure on $\Hn\simeq\R^{2n+1}$. A set is called \emph{negligible} if its Lebesgue measure is zero, unless another measure is mentioned.

\begin{theorem}\label{thm:A}
Let $\mu,\nu$ be probability measures with compact support in $\Hn$, and let $\mu\ll\cL$ or $\nu\ll\cL$. Then the secondary problem \cref{eq:secondary} has a unique solution. If $\mu\ll\cL$, this solution is induced by a map.
\end{theorem}

The second result concerns the \emph{horizontal transport density} $a_\gamma$ and its vector version $\w_\gamma$, introduced in \cite{circelli2023transport, Circelli1}. For $\gamma\in\Pi_1(\mu,\nu)$ they are defined by
\begin{align}
    \int\varphi\,da_\gamma&:=\int\left(\int_0^1\varphi(\sigma_{x,y}(t))\,|\dot\sigma_{x,y}(t)|_H\,dt\right)d\gamma(x,y),\qquad \varphi\in C_c(\Hn),\label{eq:density}\\
    \int\phi\cdot d\w_\gamma&:=\int\left(\int_0^1\langle\phi(\sigma_{x,y}(t)),\dot\sigma_{x,y}(t)\rangle_H\,dt\right)d\gamma(x,y),\qquad \phi\in C_c(\Hn,H\Hn),\label{eq:vdensity}
\end{align}
where $\sigma_{x,y}$ is a minimising geodesic from $x$ to $y$, $|\cdot|_H$ and $\langle\cdot,\cdot\rangle_H$ are the norm and the scalar product on the horizontal bundle $H\Hn$, see \cref{sec:prelim}, and $C_c(\Hn,H\Hn)$ is the space of the continuous horizontal vector fields with compact support; a vector field is called \emph{horizontal} if it has values in $H\Hn$. If $\mu$ or $\nu$ is absolutely continuous, this geodesic is unique for $\gamma$-a.e.\ $(x,y)$, and $a_\gamma$ and $\w_\gamma$ are well defined, see \cref{lem:welldefined}.

\begin{theorem}\label{thm:B}
Let $\mu,\nu$ be probability measures with compact support in $\Hn$, and let $\mu\ll\cL$ or $\nu\ll\cL$. Then the measures $a_\gamma$ and $\w_\gamma$ are independent of the choice of $\gamma\in\Pi_1(\mu,\nu)$.
\end{theorem}

The corresponding statement is known in $\R^n$, see \cite[Theorem 7.3]{Ambrosio3}; when both marginals are absolutely continuous, see also \cite[Theorem 4.1]{Feldman2} for $\R^n$ and \cite[Theorem 29]{Feldman} for Riemannian manifolds. In \cite[pp.~97--98]{Feldman2} the cost of the transport through a Borel set is written in terms of the marginals and of a Kantorovich potential, without the optimal map. Our proof is based on the counterpart of this formula in $\Hn$, see \cref{eq:formula}, and it needs no disintegration: the integral of a function $\varphi$ against $a_\gamma$ equals the integral against $\mu-\nu$ of a Borel function which depends on $\varphi$ and on a Kantorovich potential, but not on $\gamma$. For non-branching spaces with the measure contraction property, if $\mu$ is absolutely continuous with respect to the reference measure, see also \cite[Proposition 7.4 and Theorem 9.5]{Cavalletti3}, where a disintegration is used: a current $U$ which solves the equation $\partial U=\mu-\nu$ is written in terms of the distribution functions of the conditional measures of $\mu$ and $\nu$ on the maximal rays.

By \cite[Theorem 4.4 and its proof]{Circelli1}, the vector transport densities solve the Beckmann problem
\begin{equation}\label{eq:B}
    \min\bigl\{\|\w\|:\ \w \text{ finite horizontal vector measure with compact support},\ \divH\w=\mu-\nu\bigr\},
\end{equation}
where $\|\w\|$ is the total variation of $\w$ with respect to $|\cdot|_H$, and the minimum equals $m$; the definitions are recalled in \cref{sec:C}. In $\R^n$ it is known that every solution is the vector transport density of an optimal plan, see \cite[Remark 4.4]{Ambrosio3} and \cite[Theorem 2.2]{SantambrogioDM}, and hence that the solution is unique if one of the marginals is absolutely continuous, by \cite[Proposition 4.2 and Theorem 7.3]{Ambrosio3}. We prove that, under the same assumption, uniqueness holds also in $\Hn$.

\begin{theorem}\label{thm:C}
Let $\mu,\nu$ be probability measures with compact support in $\Hn$, and let $\mu\ll\cL$ or $\nu\ll\cL$. Then \cref{eq:B} has a unique solution, namely $\w=\w_\gamma$ for any $\gamma\in\Pi_1(\mu,\nu)$.
\end{theorem}

The last result concerns summability. If $\lambda$ is a finite measure on $\Hn$, we write $\lambda\in L^p$ if $\lambda\ll\cL$ and its density belongs to $L^p$, and we denote by $\|\lambda\|_p$ the $L^p$ norm of the density. For $p=\infty$ we set $\frac1p=0$. It was proved in \cite[Theorem 3.3 and Proposition 3.5]{circelli2023transport} that $a_\gamma$ is absolutely continuous for at least one $\gamma\in\Pi_1(\mu,\nu)$ if $\mu\ll\cL$, and that $a_\gamma\in L^p$ for at least one $\gamma\in\Pi_1(\mu,\nu)$ if $\mu\in L^p$ with $1\le p<\frac{2n+3}{2n+2}$. By \cref{thm:B} both properties hold for every $\gamma\in\Pi_1(\mu,\nu)$, see \cref{rem:onemarginal}.

In $\R^n$, if both marginals belong to $L^p$, then so does the transport density, for every $1\le p\le\infty$. This was proved by De Pascale and Pratelli \cite[Theorem A]{DePascalePratelli}, after the cases $p\in\{1,\infty\}$ in \cite[Theorem 4.11 and Proposition 4.17]{DePascalePratelli1} and $2\le p<\infty$ in \cite{DePascaleEvansPratelli}, and with a different method by Santambrogio \cite[Theorem 5]{Santambrogio}; for some Riemannian costs see \cite{DweikRiemannian}. In Santambrogio's proof the estimates coming from the two marginals must hold for the same optimal plan. In $\Hn$ the two estimates were proved in \cite[(3.12) and (3.14)]{circelli2023transport}, for two optimal plans which might be different. In \cref{prop:interp} and in the proof of \cref{thm:D} we prove them for the element of $\Pi_2(\mu,\nu)$, which is unique by \cref{thm:A}, and we can use the assumptions on the two marginals together.

\begin{theorem}\label{thm:D}
Let $\mu,\nu$ be probability measures with compact support in $\Hn$ and with densities in $L^p$, for some $1\le p\le\infty$. Then, for every $\gamma\in\Pi_1(\mu,\nu)$, $a_\gamma\ll\cL$ and
\[
    \|a_\gamma\|_p\le 2^{\kappa-1}\,D\,\bigl(\|\mu\|_p+\|\nu\|_p\bigr),\qquad \kappa=(2n+3)\Bigl(1-\frac1p\Bigr),\quad D=\max_{\spt\mu\times\spt\nu}d .
\]
\end{theorem}

\paragraph{Strategy.} For \cref{thm:A} we follow the method used by Champion and De Pascale in \cite[Sections 3--6]{ChampionDePascale1} for strictly convex norms in $\R^n$, and in \cite{ChampionDePascale2} for general norms, which is based on density points instead of the disintegration of measures. This method was already adapted to $\Hn$ by De Pascale and Rigot \cite{DePascale2}: Steps 1 and 2 of \cref{sec:A} follow \cite[Lemmas 4.3 and 6.2]{DePascale2}. In place of the step of \cite{ChampionDePascale1} which uses the gradient of the potential, we prove directly, without using differentiability, that the set of the \emph{branching points}, that is, of the points from which two different rays start, is negligible (\cref{prop:branch}). This fact is not new: it is known for essentially non-branching metric measure spaces with the measure contraction property, and hence for $\Hn$, see \cite[Lemma 3.5]{CavallettiMondino}, whose proof is that of \cite{CavallettiMonge}, and, for non-branching spaces, the proof of \cite[Theorem 9.5]{Cavalletti3}. For $\Hn$ it is also contained, with different proofs, in two preprints of Berry: see \cite[Lemma 6.1(b) and Corollary 6.3]{BerryRays} for ideal sub-Riemannian manifolds, and \cite[Theorem 4.1]{BerryStepTwo}, where these points are covered, in each chart, by countably many Lipschitz hypersurfaces. We give a direct proof in $\Hn$, which uses only \cref{H1} and \cref{H2}. As in \cite{CavallettiMonge}, we consider two targets at the same distance from a branching point. There, in $\mathrm{RCD}^*(K,N)$ spaces, one concludes from the fact that the optimal plans for the cost $d^2$ are induced by maps if the first marginal is absolutely continuous with respect to the reference measure, whereas we compare directly a set of branching points with two disjoint evolutions of it, an idea which is also behind \cite[Lemma 5.1]{CavallettiHuesmann}. The proof is based on a lower bound for the measure of the set of the points which divide in a given ratio the geodesics from the points of a compact set to their targets in another compact set (\cref{lem:contraction}); its model is \cite[Proposition 5.2]{ChampionDePascale1}. The same bound and \cref{prop:branch} are used in the proof of \cref{thm:A}. Since neither of them depends on the plan, the argument applies to every element of $\Pi_2(\mu,\nu)$, and not only to the limits of an approximation.

\Cref{prop:branch} is also used in the proof of \cref{thm:B}. The set of the branching points is negligible, and for every point $x$ outside it the rays which start from $x$, if there are any, form a single curve, so that we can integrate a continuous function $\varphi$ with compact support along the whole of it; the integral is $0$ if no ray starts from $x$. If $\mu\ll\cL$, the set of the branching points is negligible also for $\nu$, which may be singular, because the targets of a point outside it are outside it too (\cref{lem:rays}). The difference between the values of this integral at $x$ and at a target $y$ of $x$ is the integral of $\varphi$ along the geodesic from $x$ to $y$, and \cref{eq:formula} follows by integration with respect to any $\gamma\in\Pi_1(\mu,\nu)$.

\Cref{thm:C} follows from \cref{thm:B} and from the regularisation argument in the proof of \cite[Theorem 5.14]{Circelli1}, adapted to vector measures; for $\R^n$ see \cite[Section 4]{Ambrosio3} and \cite{SantambrogioDM}. The last step of the proof in \cref{sec:C}, that is, the convergence of the vector measures, is not contained in \cite[Theorem 5.14]{Circelli1}; its counterpart in $\R^n$ is \cite[Proposition 1.1, last statement]{SantambrogioDM}.

For \cref{thm:D} we follow the proof of \cite[Theorem 5]{Santambrogio}. We approximate the unique element of $\Pi_2(\mu,\nu)$ with optimal plans for the costs $d+\eps d^2$ and for discrete second marginals, for which the interpolation estimates can be proved directly. The passage to the limit as $\eps\to0$ is an instance of the asymptotic expansion by $\Gamma$-convergence used by Ambrosio and Pratelli \cite[Proposition 7.1]{Ambrosio2}. It also gives the convergence of the optimal maps for the costs $d+\eps d^2$ to the map of \cref{thm:A}, see \cref{cor:stability}, which is the counterpart of \cite[Theorem 7.1(ii)]{Ambrosio2}.

\begin{remark}[On the classical approach]\label{rem:classical}
In $\R^n$ the counterpart of \cref{thm:A}, for an absolutely continuous $\mu$, is usually proved by a reduction to dimension one, which goes back to Sudakov, see \cite{Ambrosio3} and \cite[Theorems 6.1, 6.2 and 7.2]{Ambrosio2}. One decomposes the transport set into maximal transport rays, disintegrates $\mu$ along them, and replaces the plan on each ray with the monotone rearrangement between its marginals. The delicate point is to show that the conditional measures of $\mu$ on the rays have no atoms. For the Euclidean norm this is deduced from the following two facts: the direction of the ray through $x$ is $-\nabla u(x)$, where $u$ is a Kantorovich potential, and $\nabla u$ is countably Lipschitz on the transport set, by semiconcavity estimates, see \cite[Proposition 4.2 and Theorem 4.3]{Ambrosio3}. Hence the family of the rays is regular enough to apply a change of variables.

This argument does not carry over directly to $\Hn$. As we have seen before \cref{thm:A}, the horizontal gradient $\nabla_Hu(x)$ determines the unit initial velocity of a ray which starts from $x$, but not the ray, which depends also on the parameter $\theta$ of \cref{sec:prelim}. Therefore, even if $\nabla_Hu$ were countably Lipschitz, this alone would not control how the rays vary with $x$.

This does not mean that a disintegration along the maximal rays is impossible in $\Hn$. The absolute continuity of the conditional measures can be obtained in a different way, from the non-branching and the measure contraction properties, see \cite[Theorem 9.5]{Cavalletti3} and \cite[Theorem 3.6]{CavallettiMondino}. It can also be obtained by using the full differential of $u$ instead of the horizontal gradient: by the preprint \cite[Theorem 4.1 and Lemma 7.2]{BerryRays}, $u$ is differentiable in the usual sense at the interior points of the rays, and its differential determines the curve on which the rays through the point lie; moreover, for every $\sigma>0$ the differential is Lipschitz on the points of a compact set which lie on a ray at distance at least $\sigma$ from both its ends. The absolute continuity is then \cite[Proposition 7.5]{BerryRays}. Once this property is known, and since the points which lie on a ray but are not interior points of any ray form a negligible set by \cite[Corollary 6.3]{BerryRays}, \cref{thm:A} can also be proved with the one-dimensional argument described above. If only $\nu\ll\cL$, the uniqueness is reduced to the case $\mu\ll\cL$ by exchanging the marginals, as at the end of Step 4 in \cref{sec:A}. If $\mu\ll\cL$, on each maximal ray the monotone rearrangement minimises the integral of the distance among the plans with the given marginals, and it is the only one which minimises the integral of the squared distance; the mass which does not lie on any ray is not moved. Hence every element of $\Pi_2(\mu,\nu)$ coincides with its rearrangement and is induced by a map, and the uniqueness follows from the convexity of $\Pi_2(\mu,\nu)$. We have chosen a proof without disintegration for two reasons. First, it needs neither a quotient space of maximal rays nor measurable selections: besides cyclical monotonicity and density points, its main tools are \cref{lem:contraction} and the fact that branching points are negligible. Second, the negligibility of the branching points is also what we need for \cref{thm:B}. With a disintegration one has to show that the conditional measures of $\nu$ do not depend on the plan, and this requires some care at the final points which are common to several maximal rays, whereas formula \cref{eq:formula} holds for all optimal plans at once.
\end{remark}

\section{Preliminaries}\label{sec:prelim}

\subsection{The Heisenberg group}

We identify $\Hn$ with $\R^{2n+1}$, with the group law
\[
    x\cdot y=\Bigl(x_1+y_1,\ldots,x_{2n}+y_{2n},\ x_{2n+1}+y_{2n+1}+\tfrac12\sum_{j=1}^n(x_jy_{n+j}-x_{n+j}y_j)\Bigr)
\]
and the left-invariant horizontal vector fields $X_j=\partial_j-\frac{x_{n+j}}2\partial_{2n+1}$, $X_{n+j}=\partial_{n+j}+\frac{x_j}2\partial_{2n+1}$, $1\le j\le n$. The identity is $0$, and the inverse of $x$ is $-x$. The \emph{horizontal bundle} $H\Hn$ is the subbundle of the tangent bundle which is spanned by $X_1,\ldots,X_{2n}$ at every point. The norm $|\cdot|_H$ on $H\Hn$ is the one for which $X_1,\ldots,X_{2n}$ are orthonormal, and $\langle\cdot,\cdot\rangle_H$ is the corresponding scalar product. The sub-Riemannian distance $d$ is the infimum of the lengths $\ell(\sigma)=\int_0^1|\dot\sigma|_H\,dt$ of the horizontal curves $\sigma:[0,1]\to\Hn$ joining two points. Here a curve is called \emph{horizontal} if it is absolutely continuous, as a curve in $\R^{2n+1}$, and $\dot\sigma(t)\in H\Hn$ for a.e.\ $t$.

Since the vector fields $X_j$ are left-invariant, so is $d$, that is, $d(z\cdot x,z\cdot y)=d(x,y)$. For $\tau>0$ the dilation
\[
    \delta_\tau(x)=(\tau x_1,\ldots,\tau x_{2n},\tau^2x_{2n+1})
\]
is an automorphism of the group which maps $X_j$ to $\tau X_j$, and therefore $d(\delta_\tau(x),\delta_\tau(y))=\tau\,d(x,y)$. We write $\leb E:=\cL(E)$ for the Lebesgue measure of a set $E$. This measure is invariant under left and right translations, and $\delta_\tau$ multiplies it by $\tau^{2n+2}$.

We denote by $B(x,r)$ and $\bar B(x,r)$ the open and the closed balls of $d$. The distance $d$ induces the Euclidean topology, the closed balls are compact, and $\leb{B(x,r)}=r^{2n+2}\leb{B(0,1)}$. In particular $\cL$ is doubling, and the Lebesgue density theorem holds for the balls of $d$: a.e.\ point of a measurable set $E$ is a \emph{density point} of $E$, i.e.\ $\leb{E\cap B(x,r)}/\leb{B(x,r)}\to1$ as $r\to0$. Moreover, any two points are joined by a length-minimising horizontal curve. For these facts see \cite[Sections 3.2 and 6]{DePascale2} and \cite[Section 2.1]{Circelli1}; the compactness of the closed balls follows from the Hopf--Rinow theorem, because $(\Hn,d)$ is a complete and locally compact length space.

A \emph{geodesic} is a horizontal curve $\sigma$ with $\ell(\sigma)=d(\sigma(0),\sigma(1))$, parametrised with constant speed on $[0,1]$. Thus any two points are joined by at least one geodesic. Let $L=\{(0,\ldots,0,s):s\in\R\}$ be the centre of $\Hn$ and $L_y=y\cdot L$. This is a line, so that $\leb{L_y}=0$, and $x\in L_y$ if and only if $y\in L_x$. The geodesics starting from $0$ are explicit \cite[Theorem 2.1]{Circelli1}: they are the curves
\[
    \sigma_{\chi,\theta}(t)=\Phi(t\chi,t\theta),\qquad \chi\in\R^{2n}\setminus\{0\},\ \theta\in[-2\pi,2\pi],
\]
together with the constant one. The components of $\Phi$ are
\begin{align*}
    \Phi_j(\chi,\theta)&=\frac{\chi_j\sin\theta-\chi_{n+j}(1-\cos\theta)}\theta,\qquad 1\le j\le n,\\
    \Phi_{n+j}(\chi,\theta)&=\frac{\chi_{n+j}\sin\theta+\chi_j(1-\cos\theta)}\theta,\qquad 1\le j\le n,\\
    \Phi_{2n+1}(\chi,\theta)&=|\chi|^2\,\frac{\theta-\sin\theta}{2\theta^2},
\end{align*}
extended to $\theta=0$ by continuity, that is, $\Phi(\chi,0)=(\chi,0)$. The map $\Phi$ is smooth, and $|\dot\sigma_{\chi,\theta}|_H=|\chi|$. The initial velocity of $\sigma_{\chi,\theta}$ is $\sum_j\chi_jX_j(0)$ and does not depend on $\theta$.

The map $\Phi$ is a $C^\infty$ diffeomorphism from $(\R^{2n}\setminus\{0\})\times(-2\pi,2\pi)$ onto $\Hn\setminus L$, see \cite[Proposition 3.9]{Rigot} and the proof of \cite[Lemma 3.4]{DePascale2}, while $\Phi(\chi,\pm2\pi)\in L$. By left invariance the geodesics starting from $x$ are the curves $x\cdot\sigma_{\chi,\theta}$ and the constant one. Hence, if $x\notin L_y$, there is a unique geodesic $\sigma_{x,y}$ from $x$ to $y$. We also write $\sigma_{x,x}$ for the constant curve. If $x\in L_y$ and $x\ne y$, there are infinitely many geodesics from $x$ to $y$, see \cite[Theorem 2.1(2)]{Circelli1}. For $t\in[0,1)$ we set
\[
    T_y^t:\Hn\setminus L_y\to\Hn,\qquad T^t_y(x)=\sigma_{x,y}(t).
\]
If $x=y\cdot\Phi(\chi,\theta)$ with $\chi\ne0$ and $|\theta|<2\pi$, then $\sigma_{x,y}$ is the geodesic $y\cdot\sigma_{\chi,\theta}$ run backwards. Therefore
\[
    T^t_y(y\cdot\Phi(\chi,\theta))=y\cdot\Phi((1-t)\chi,(1-t)\theta),
\]
and $T_y^t$ is a $C^\infty$ diffeomorphism of $\Hn\setminus L_y$ onto an open subset of $\Hn\setminus L_y$. We shall use the following two facts.

\begin{enumerate}[label=(H\arabic*), ref=(H\arabic*), leftmargin=3em]
\item\label{H1} \emph{Non-branching.} Two geodesics, parametrised by arc length, which coincide on a non-trivial interval coincide on the intersection of their intervals of definition \cite[Proposition 3.3]{DePascale2}.
\item\label{H2} \emph{Measure contraction.} For every $y\in\Hn$, $t\in[0,1)$ and every Borel set $E\subset\Hn\setminus L_y$,
\[
    \leb{T^t_y(E)}\ge(1-t)^{2n+3}\,\leb E .
\]
The set $T^t_y(E)$ is Borel, because $T^t_y$ is a homeomorphism of $\Hn\setminus L_y$ onto an open set. Equivalently, the Jacobian determinant of $T^t_y$ is at least $(1-t)^{2n+3}$ in absolute value at every point of $\Hn\setminus L_y$. This is the property $\mathrm{MCP}(0,2n+3)$, proved by Juillet \cite[Theorem 2.3]{Juillet}.
\end{enumerate}

In \cref{H1} the geodesics may be defined on any two compact intervals. According to our definition a geodesic has constant speed on $[0,1]$, so that it has to be reparametrised before \cref{H1} is applied.

The two forms of \cref{H2} are equivalent for the following reason. Let $J$ be the absolute value of the Jacobian determinant of $T^t_y$. By the change of variables formula $\leb{T^t_y(E)}=\int_EJ\,dx$ for every Borel set $E\subset\Hn\setminus L_y$. If $J\ge(1-t)^{2n+3}$, the estimate for the sets follows. Conversely, if the estimate holds for every bounded Borel set, then $J\ge(1-t)^{2n+3}$ a.e., and hence at every point, because $J$ is continuous.

In \cite{Juillet} the measure contraction property is written for the preimages of a set, for a.e.\ $y$, and with the parameter $s=1-t$. To obtain \cref{H2} we apply it to the set $T^t_y(E)$, whose preimage is $E$ up to a negligible set, and we pass to every $y$ by left invariance. The conventions on the group law are also different: the map $(x_1,\ldots,x_{2n},x_{2n+1})\mapsto(x_1,\ldots,x_{2n},-4x_{2n+1})$ transforms ours into those of \cite{Juillet}. It is an isometry between the two distances, and it multiplies the Lebesgue measure by $4$, without any effect on the estimate. The group law is normalised differently in \cite{Rigot} and \cite{DePascale2} too. Again a linear isomorphism leads to our conventions, and the statements quoted above are not affected.

A function $f:\Hn\to\R$ is \emph{Pansu-differentiable} at $x$ if there is $p\in\R^{2n}$ such that
\[
    f(x\cdot h)=f(x)+\sum_{j=1}^{2n}p_jh_j+o(d(0,h))\qquad\text{as }h\to0 .
\]
The vector $p$ is then unique, and $\nabla_Hf(x)=\sum_jp_jX_j(x)$ is the \emph{horizontal gradient} of $f$ at $x$. If $f$ is smooth near $x$, then it is Pansu-differentiable at $x$ and $p_j=X_jf(x)$.

\subsection{Transport rays}

Throughout the paper $\mu$ and $\nu$ are probability measures with compact support. We denote by $\weakto$ the weak convergence of finite measures, in duality with the bounded continuous functions; for vector measures it is understood componentwise. Every plan in $\Pi(\mu,\nu)$ is \emph{concentrated} on the compact set $\spt\mu\times\spt\nu$, that is, the complement of this set is negligible for the plan. Hence $\Pi(\mu,\nu)$ is weakly compact, its weak topology is metrisable, and $\gamma\mapsto\int c\,d\gamma$ is weakly continuous on it for every continuous function $c:\Hn\times\Hn\to\R$. In particular $\Pi_1(\mu,\nu)$ is not empty and it is weakly compact.

By Kantorovich duality, see \cite[Theorem 2.5]{DePascale2}, there is a function $u:\Hn\to\R$, 1-Lipschitz with respect to $d$, such that $\gamma\in\Pi(\mu,\nu)$ belongs to $\Pi_1(\mu,\nu)$ if and only if $u(x)-u(y)=d(x,y)$ for $\gamma$-a.e.\ $(x,y)$. Equivalently, $\int u\,d(\mu-\nu)=m$, as in the introduction, because $\int d\,d\gamma-\int u\,d(\mu-\nu)=\int\bigl(d(x,y)-u(x)+u(y)\bigr)\,d\gamma(x,y)$ for every $\gamma\in\Pi(\mu,\nu)$, and the last integrand is non-negative. We fix such a \emph{Kantorovich potential} $u$ and write
\[
    x\to y\quad\Longleftrightarrow\quad u(x)-u(y)=d(x,y).
\]
If $x\to y$ we say that $y$ is a \emph{target} of $x$, as in the introduction; the set of the targets of $x$ is denoted by $\Gamma_u(x)$ in \cite[Section 3.1]{CavallettiMondino}. The set $\{(x,y):x\to y\}$ is closed, because $u$ and $d$ are continuous, and it contains the diagonal. The following two properties hold.
\begin{enumerate}[label=(R\arabic*), ref=(R\arabic*), leftmargin=3em]
\item\label{R1} If $x\to z$ and $z\to y$, then $x\to y$ and $d(x,y)=d(x,z)+d(z,y)$. In this case we write $x\to z\to y$.
\item\label{R2} If $x\to y$ and $d(x,y)=d(x,z)+d(z,y)$, then $x\to z\to y$. In particular this holds if $z$ lies on a geodesic from $x$ to $y$.
\end{enumerate}
Both follow from the fact that $u$ is 1-Lipschitz. Under the assumptions of \cref{R1} we have
\[
    d(x,z)+d(z,y)=u(x)-u(y)\le d(x,y)\le d(x,z)+d(z,y),
\]
and all the terms coincide. Under the assumptions of \cref{R2} we have
\[
    d(x,y)=[u(x)-u(z)]+[u(z)-u(y)]\le d(x,z)+d(z,y)=d(x,y),
\]
so that the two terms in brackets are equal to $d(x,z)$ and $d(z,y)$ respectively. If $z$ lies on a geodesic from $x$ to $y$, the two arcs into which $z$ divides it have total length $d(x,y)$; hence $d(x,z)+d(z,y)\le d(x,y)$, and equality holds by the triangle inequality.

\begin{definition}\label{def:branch}
Let $y_1,y_2$ be targets of $x$. We say that they are \emph{aligned} from $x$ if $d(y_1,y_2)=|d(x,y_1)-d(x,y_2)|$. We denote by $A_+$ the set of the points $x\in\Hn$ which have two targets that are not aligned from $x$.
\end{definition}

If $y_1,y_2$ are aligned from $x$ and $d(x,y_1)\le d(x,y_2)$, then $u(y_1)-u(y_2)=d(x,y_2)-d(x,y_1)=d(y_1,y_2)$, that is, $x\to y_1\to y_2$. The relation $\to$ and the set $A_+$ depend on $u$. Their definitions make sense for any function which is 1-Lipschitz with respect to $d$, and the properties \cref{R1,R2}, as well as the previous observation, hold for it.

\begin{remark}\label{rem:pansu}
Pansu-differentiability of $u$ at $x$ does not imply that $x\notin A_+$. To see this, let $\chi\in\R^{2n}\setminus\{0\}$, let $\theta_1\ne\theta_2$ in $(-2\pi,2\pi)$, let $y_i=\sigma_{\chi,\theta_i}(1)$, and consider the function
\[
    u(z)=\min_{i=1,2}\bigl(d(z,y_i)-|\chi|\bigr)
\]
in place of the potential fixed above. It is 1-Lipschitz, and since $d(0,y_i)=|\chi|$ we have $u(0)=0$ and $u(y_1)=u(y_2)=-|\chi|$. Hence $0\to y_1$ and $0\to y_2$. Denoting in this remark by $\delta_z$ the Dirac mass at the point $z\in\Hn$, and not a dilation, we see in particular that $u$ is a Kantorovich potential for $\mu=\delta_0$ and $\nu=\frac12(\delta_{y_1}+\delta_{y_2})$, because $\delta_0\otimes\nu$ is the only plan in $\Pi(\mu,\nu)$. The points $y_1$ and $y_2$ are different, because $\Phi$ is injective, and they have the same distance from $0$, so that $0\in A_+$.

On the other hand $0\notin L_{y_i}$. By \cite[Lemma 3.4]{Circelli1} the function $d(\cdot,y_i)$ is smooth near $0$, and its horizontal gradient at $0$ is the normalised final velocity of the geodesic from $y_i$ to $0$. This geodesic is $\sigma_{\chi,\theta_i}$ run backwards, and therefore the gradient is $-|\chi|^{-1}\sum_j\chi_jX_j(0)$ for $i=1$ and for $i=2$. The two functions $d(\cdot,y_i)-|\chi|$ vanish at $0$ and have the same horizontal gradient there. Hence they have the same first-order expansion at $0$, and so does their minimum $u$, which is therefore Pansu-differentiable at $0$.
\end{remark}

\subsection{Length of curves}

We endow $C([0,1],\Hn)$ with the topology of uniform convergence with respect to $d$. Since $d$ induces the Euclidean topology and $[0,1]$ is compact, this is the same as uniform convergence in $\R^{2n+1}$. For $\sigma\in C([0,1],\Hn)$ let
\[
    \ell(\sigma)=\sup\sum_{i=1}^Nd(\sigma(t_{i-1}),\sigma(t_i))\in[0,+\infty],
\]
where the supremum is taken over all the partitions $0=t_0<t_1<\cdots<t_N=1$. By part (iii) of the next lemma this agrees with the length defined above if $\sigma$ is horizontal. For $t\in[0,1]$ let $e_t(\sigma)=\sigma(t)$, and for $x\in\Hn$ let $\pr(x)=(x_1,\ldots,x_{2n})$. The facts collected in the next lemma are well known; for (ii), (iii) and (iv) see \cite[Section 1.2]{Juillet} and \cite[Section 1]{HajlaszZimmerman}. We include the short arguments, except for the main part of (iii), for which we refer to \cite{HajlaszZimmerman}.

\begin{lemma}\label{lem:curves}
\begin{enumerate}[label=(\roman*)]
\item We have $\ell(\sigma)\ge d(\sigma(0),\sigma(1))$ for every $\sigma\in C([0,1],\Hn)$, and the function $\ell$ is lower semicontinuous on $C([0,1],\Hn)$. If $s:[0,1]\to[0,1]$ is continuous, non-decreasing and surjective, then $\ell(\sigma\circ s)=\ell(\sigma)$.
\item If $\sigma$ is horizontal, the components of $\dot\sigma$ with respect to $X_1,\ldots,X_{2n}$ are the derivatives of the first $2n$ coordinates of $\sigma$, and $|\dot\sigma|_H$ is the Euclidean norm of the derivative of $\pr\circ\sigma$. In particular $|\pr(x)-\pr(y)|\le d(x,y)$ for every $x,y\in\Hn$.
\item If $\sigma\in C([0,1],\Hn)$ is $k$-Lipschitz with respect to $d$, then $\sigma$ is horizontal and $|\dot\sigma|_H\le k$ a.e. If $\sigma$ is horizontal, then $\ell(\sigma)=\int_0^1|\dot\sigma|_H\,dt$.
\item A curve $\sigma\in C([0,1],\Hn)$ is a geodesic if and only if $d(\sigma(s),\sigma(t))=|s-t|\,d(\sigma(0),\sigma(1))$ for every $s,t\in[0,1]$. In particular, uniform limits of geodesics are geodesics.
\end{enumerate}
\end{lemma}
\begin{proof}
(i) The function $\ell$ is a supremum of continuous functions of $\sigma$, and one of them is $d(\sigma(0),\sigma(1))$. Let $s$ be as in the statement. If $(t_i)$ is a partition of $[0,1]$, then $(s(t_i))$ is a partition of $[0,1]$ up to repetitions, which do not contribute to the sum. Conversely, since $s$ is surjective and non-decreasing, every partition is obtained in this way. Therefore the two suprema coincide.

(ii) For $j\le2n$ the first $2n$ coordinates of $X_j$ are those of $\partial_j$. This gives the first statement. If $\sigma$ is a horizontal curve from $x$ to $y$, then $|\pr(x)-\pr(y)|\le\int_0^1|\dot\sigma|_H\,dt$, and we take the infimum over $\sigma$.

(iii) By \cite[Proposition 1.1]{HajlaszZimmerman} every curve which is Lipschitz with respect to $d$ is horizontal, and the second statement holds. The conventions on the group law are there those of \cite{Juillet}; the linear isomorphism of \cref{sec:prelim} which leads to them maps the fields $X_j$ to the corresponding ones, and therefore it preserves horizontal curves and their speed. If $\sigma$ is horizontal, by the definition of $d$ we have
\begin{equation}\label{eq:arc}
    d(\sigma(s),\sigma(t))\le\int_s^t|\dot\sigma|_H\,dr\qquad\text{for }0\le s<t\le1 .
\end{equation}
If $\sigma$ is $k$-Lipschitz, we apply the second statement to the restriction of $\sigma$ to $[s,t]$, whose length is at most $k(t-s)$. We obtain $\int_s^t|\dot\sigma|_H\,dr\le k(t-s)$ for every $s<t$, and hence $|\dot\sigma|_H\le k$ a.e.

(iv) Let $\lambda=d(\sigma(0),\sigma(1))$. If $\sigma$ is a geodesic, then $|\dot\sigma|_H=\lambda$ a.e., and by \cref{eq:arc} we have $d(\sigma(s),\sigma(t))\le|s-t|\,\lambda$ for every $s,t$. If the inequality were strict for some $s<t$, by the triangle inequality we would get $\lambda<s\lambda+(t-s)\lambda+(1-t)\lambda=\lambda$. Conversely, if the equality holds for every $s,t$, then $\sigma$ is $\lambda$-Lipschitz. By (iii) it is horizontal with $|\dot\sigma|_H\le\lambda$ a.e., and since $\int_0^1|\dot\sigma|_H\,dt\ge\lambda$ we have $|\dot\sigma|_H=\lambda$ a.e. Hence $\sigma$ is a geodesic. The last statement holds because the equality is preserved by uniform limits.
\end{proof}

\section{Branching points are negligible}\label{sec:branch}

The objects defined below by means of the relation $\to$ depend on the potential $u$ fixed in \cref{sec:prelim}. We shall only use that $u$ is 1-Lipschitz with respect to $d$, except in the last statement of \cref{lem:rays} and in \cref{lem:welldefined}, where $u$ has to be a Kantorovich potential for the pair $(\mu,\nu)$.

For $x,y\in\Hn$ and $t\in(0,1)$ let $Z_t(x,y)$ be the set of the points $z$ with $d(x,z)=t\,d(x,y)$ and $d(z,y)=(1-t)\,d(x,y)$. It is the set of the points $\sigma(t)$, where $\sigma$ is a geodesic from $x$ to $y$: these points belong to $Z_t(x,y)$ by \cref{lem:curves}(iv), and conversely, if $z\in Z_t(x,y)$, a geodesic from $x$ to $z$ followed by one from $z$ to $y$ is, after a reparametrisation, a geodesic $\sigma$ from $x$ to $y$ with $\sigma(t)=z$. In particular, if $x\notin L_y$, the set $Z_t(x,y)$ contains $T^t_y(x)$. For compact sets $A,K\subset\Hn$ we define
\[
    \Lambda_t(A,K)=\bigcup\{Z_t(x,y):\ x\in A,\ y\in K,\ x\to y\}.
\]
This set is compact. Indeed, it is the projection on the third factor of the set of the triples $(x,y,z)$ with $x\in A$, $y\in K$, $x\to y$ and $z\in Z_t(x,y)$, which is closed, because $u$ and $d$ are continuous, and bounded. The next lemma says that, if every point of $A$ has a target in $K$ and each point of $A$ is moved towards all its targets in $K$, along all the geodesics, by the fraction $t$ of the distance, the measure of the set that we obtain is at least $(1-t)^{2n+3}\leb A$. An estimate of this kind, for non-branching spaces with the measure contraction property, is \cite[Lemma 9.4]{Cavalletti3}. We follow the proof of \cite[Proposition 5.2, Steps 3--5]{ChampionDePascale1} for $\R^n$: one replaces $K$ with finite sets and assigns to each point of $A$ only one of their points, in such a way that the points of $A$ which are moved towards different points have disjoint images, and then one passes to the limit. Here \cref{H2} takes the place of the computation of the volume of a cone.

\begin{lemma}\label{lem:contraction}
Let $A,K\subset\Hn$ be compact, and assume that every $x\in A$ has a target in $K$. Then, for every $t\in(0,1)$,
\[
    \leb{\Lambda_t(A,K)}\ge(1-t)^{2n+3}\,\leb A .
\]
\end{lemma}
\begin{proof}
We may assume that $A\ne\emptyset$, and then $K\ne\emptyset$. Let $(y_k)_{k\ge0}$ be a dense sequence in $K$. For $N\in\N$ and $x\in A$ let
\[
    m_N(x)=\min_{0\le j\le N}\bigl(u(y_j)+d(x,y_j)\bigr),
\]
and let $A^N_k$ be the set of the $x\in A$ such that $k$ is the smallest index $j\le N$ which realises $m_N(x)$. The sets $A^N_0,\ldots,A^N_N$ form a partition of $A$. They are Borel, because each of them is defined by finitely many inequalities, strict or not, between continuous functions on $A$.

\emph{Step 1.} If $k<l\le N$, $x_k\in A^N_k$ and $x_l\in A^N_l$, then $Z_t(x_k,y_k)\cap Z_t(x_l,y_l)=\emptyset$. Indeed, for a point $z$ in the intersection we would have
\begin{align*}
u(y_k)+d(z,y_k)&=u(y_k)+d(x_k,y_k)-d(x_k,z)\le u(y_l)+d(x_k,y_l)-d(x_k,z)\\
&\le u(y_l)+d(z,y_l)=u(y_l)+d(x_l,y_l)-d(x_l,z)\\
&<u(y_k)+d(x_l,y_k)-d(x_l,z)\le u(y_k)+d(z,y_k),
\end{align*}
where the strict inequality holds because $l$ is the \emph{smallest} index realising $m_N(x_l)$ and $k<l$. This is a contradiction.

\emph{Step 2.} Let $\Lambda^N$ be the union of the sets $Z_t(x,y_k)$ over all $x\in A$ and $k\le N$ such that $u(y_k)+d(x,y_k)=m_N(x)$. For each $k$ the pairs $(x,z)$ with $x\in A$, $u(y_k)+d(x,y_k)=m_N(x)$ and $z\in Z_t(x,y_k)$ form a compact set. Hence $\Lambda^N$ is compact, because it is a finite union of projections of compact sets. It contains the sets $T^t_{y_k}(A^N_k\setminus L_{y_k})$, $k\le N$, which are Borel, as observed in \cref{H2}, and pairwise disjoint by Step 1. Since $\leb{L_{y_k}}=0$, \cref{H2} yields
\[
    \leb{\Lambda^N}\ge\sum_{k=0}^N(1-t)^{2n+3}\,\leb{A^N_k}=(1-t)^{2n+3}\,\leb A .
\]
The points of $\Lambda^N$ have distance at most $t\max_{A\times K}d$ from $A$, so that all the sets $\Lambda^N$ are contained in the same bounded set, which has finite measure. Hence $\Lambda^\infty:=\bigcap_{M}\bigcup_{N\ge M}\Lambda^N$ satisfies
\[
    \leb{\Lambda^\infty}=\lim_{M\to\infty}\Bigl|\bigcup_{N\ge M}\Lambda^N\Bigr|\ge\limsup_{N\to\infty}\leb{\Lambda^N}\ge(1-t)^{2n+3}\,\leb A .
\]

\emph{Step 3.} We show that $\Lambda^\infty\subset\Lambda_t(A,K)$, which completes the proof. Let $z\in\Lambda^\infty$. There are $N_i\to\infty$, $x_i\in A$ and $k_i\le N_i$ such that $z\in Z_t(x_i,y_{k_i})$ and
\[
    u(y_{k_i})+d(x_i,y_{k_i})=m_{N_i}(x_i).
\]
Up to a subsequence $x_i\to x\in A$ and $y_{k_i}\to y\in K$, and then $z\in Z_t(x,y)$ by the continuity of $d$. The functions $m_N$ are 1-Lipschitz, and by the density of $(y_k)$ they decrease pointwise to $m_\infty(x'):=\min_{y'\in K}(u(y')+d(x',y'))$ as $N\to\infty$. Therefore
\[
    |m_{N_i}(x_i)-m_\infty(x)|\le d(x_i,x)+|m_{N_i}(x)-m_\infty(x)|\to0,
\]
and in the limit $u(y)+d(x,y)=m_\infty(x)$, because $u$ and $d$ are continuous. Now $u(y')+d(x,y')\ge u(x)$ for every $y'$, with equality if $y'$ is a target of $x$, and $x$ has a target in $K$. Hence $m_\infty(x)=u(x)$, that is, $x\to y$. Thus $z\in\Lambda_t(A,K)$.
\end{proof}

\begin{proposition}\label{prop:branch}
The set $A_+$ is a countable union of compact sets, and $\leb{A_+}=0$.
\end{proposition}
\begin{proof}
\emph{Step 1: covering.} Let $x\in A_+$, and let $y_1,y_2$ be targets of $x$ that are not aligned, with $r:=d(x,y_1)\le d(x,y_2)$. Then $r>0$, because $x$ itself is aligned with every target of $x$. Let $y_2'$ be the point at distance $r$ from $x$ on a geodesic from $x$ to $y_2$. By \cref{R2} it is a target of $x$. Moreover $y_2'\neq y_1$, because otherwise $d(y_1,y_2)=d(x,y_2)-d(x,y_1)$, and $y_1,y_2$ would be aligned. Replacing $y_2$ with $y_2'$ we may therefore assume that
\begin{equation}\label{eq:equal}
    y_1\neq y_2,\qquad d(x,y_1)=d(x,y_2)=r>0 .
\end{equation}

Let $\mathcal Q\subset\Hn$ be countable and dense. For $p,q_1,q_2\in\mathcal Q$ and rational $\rho>0$, let $K_i=\bar B(q_i,\rho)$, let
\[
    A=A(p,q_1,q_2,\rho)=\{x\in\bar B(p,\rho):\ \exists\,y_1\in K_1,\,y_2\in K_2 \text{ targets of }x\text{ with } d(x,y_1)=d(x,y_2)\},
\]
and consider only those choices for which
\begin{equation}\label{eq:separation}
    \dist(K_1,K_2)>8\rho,\qquad \dist(\bar B(p,\rho),K_1\cup K_2)>0 .
\end{equation}
Each $A$ is compact. Indeed, it is the projection on the first factor of the set of the triples $(x,y_1,y_2)\in\bar B(p,\rho)\times K_1\times K_2$ with $x\to y_1$, $x\to y_2$ and $d(x,y_1)=d(x,y_2)$. This set is closed, because the relation $\to$ is closed and $d$ is continuous, and it is contained in a product of closed balls, which are compact.

By \cref{eq:separation} the points $y_1,y_2$ in the definition of $A$ are different, and since they have the same distance from $x$ they are not aligned, so that $A\subset A_+$. Conversely, if $x\in A_+$ and $y_1,y_2$ are as in \cref{eq:equal}, we choose a rational $\rho$ with $0<\rho<\frac1{20}\min\{r,d(y_1,y_2)\}$ and points $p,q_1,q_2\in\mathcal Q$ at distance less than $\rho$ from $x,y_1,y_2$ respectively. Then $\bar B(p,\rho)\subset\bar B(x,2\rho)$ and $K_i\subset\bar B(y_i,2\rho)$. Hence $\dist(K_1,K_2)\ge d(y_1,y_2)-4\rho>8\rho$ and $\dist(\bar B(p,\rho),K_i)\ge r-4\rho>0$, so that \cref{eq:separation} holds and $x\in A$. This proves that $A_+$ is the union of countably many compact sets $A$ as above. It remains to show that $\leb A=0$ for each of them.

\emph{Step 2: two disjoint evolutions.} Fix $A$, $K_1$, $K_2$ as in Step 1. If $x\in A$, $z_1\in K_1$ and $z_2\in K_2$, then
\begin{equation}\label{eq:quasi}
    |d(x,z_1)-d(x,z_2)|\le4\rho,
\end{equation}
because $x$ has targets $y_i\in K_i$ at the same distance from $x$, and $d(y_i,z_i)\le2\rho$. We claim that
\[
    \Lambda_t(A,K_1)\cap\Lambda_t(A,K_2)=\emptyset\qquad\text{for every }t\in(0,1).
\]
Assume that $z$ belongs to the intersection. By \cref{R2} there are $x_i\in A$ and $z_i\in K_i$ with $x_1\to z\to z_1$ and $x_2\to z\to z_2$. We have $x_1\ne z_1$ by \cref{eq:separation}, and $d(x_1,z)=t\,d(x_1,z_1)$, so that $x_1\neq z$. By \cref{R1} also $x_1\to z\to z_2$.

We fix a geodesic from $x_1$ to $z$ and we continue it with a geodesic from $z$ to $z_1$, and with one from $z$ to $z_2$. For $i=1,2$ we obtain a horizontal curve from $x_1$ to $z_i$, whose length is $d(x_1,z)+d(z,z_i)=d(x_1,z_i)$ by \cref{R1}. Hence, parametrised by arc length from $x_1$, the two curves are geodesics, defined on $[0,d(x_1,z_1)]$ and on $[0,d(x_1,z_2)]$. They coincide on $[0,d(x_1,z)]$, which is a non-trivial interval because $x_1\ne z$. By \cref{H1} they coincide on the intersection of their domains, that is, one of them is a restriction of the other. Therefore $z_1$ and $z_2$ lie on the same geodesic starting from $x_1$, at distance $d(x_1,z_1)$ and $d(x_1,z_2)$ from $x_1$. By \cref{eq:quasi} we get
\[
    d(z_1,z_2)=|d(x_1,z_1)-d(x_1,z_2)|\le4\rho,
\]
which contradicts \cref{eq:separation}.

\emph{Step 3: conclusion.} We may assume that $A\ne\emptyset$. Every point of $A$ has a target in $K_1$ and one in $K_2$. Let $M$ be the maximum of $d$ on $A\times(K_1\cup K_2)$. Both sets $\Lambda_t(A,K_i)$ are contained in $A_{tM}:=\{z:\dist(z,A)\le tM\}$. They are compact, and disjoint by Step 2. Hence \cref{lem:contraction} gives
\[
    2(1-t)^{2n+3}\,\leb A\le\leb{\Lambda_t(A,K_1)}+\leb{\Lambda_t(A,K_2)}\le\leb{A_{tM}} .
\]
As $t\to0$, the sets $A_{tM}$ are bounded and decrease to $A$, because $A$ is closed, so that the right-hand side converges to $\leb A$. Hence $2\leb A\le\leb A<\infty$, and $\leb A=0$.
\end{proof}

We now describe the targets of a point. For $x\in\Hn$ let $S(x)=\{d(x,y):x\to y\}$. This set contains $0$, because $x\to x$. It is an interval: if $y$ is a target of $x$ at distance $s$ and $0\le s'\le s$, the point at distance $s'$ from $x$ on a geodesic from $x$ to $y$ is a target of $x$ by \cref{R2}, so that $s'\in S(x)$. Finally, $S(x)$ is closed. Indeed, let $s_k\in S(x)$ converge to $s$, and let $y_k$ be a target of $x$ at distance $s_k$. The points $y_k$ are contained in a closed ball, which is compact, and each of their limit points $y$ satisfies $x\to y$ and $d(x,y)=s$.

Let now $x\notin A_+$. Two targets of $x$ at the same distance from $x$ are aligned, and therefore they coincide. Hence for every $s\in S(x)$ there is exactly one target of $x$ at distance $s$, which we denote by $g(x,s)$. By alignment
\begin{equation}\label{eq:isometry}
    d(g(x,s),g(x,s'))=|s-s'|\qquad\text{for every }s,s'\in S(x).
\end{equation}
We call the curve $s\mapsto g(x,s)$, $s\in S(x)$, the \emph{forward ray} from $x$. It reduces to the point $x$ if $S(x)=\{0\}$, and it is unbounded if $S(x)=[0,\infty)$. By part (i) of the next lemma, for every $s\in S(x)$ with $s>0$ its restriction to $[0,s]$ is the geodesic from $x$ to $g(x,s)$, parametrised by arc length.

The structure of the transport rays away from the branching points is well known, see \cite[Section 3]{CavallettiMondino} and \cite[Section 3]{Cavalletti3}, and the uniqueness of the geodesic in the last statement is \cite[Lemma 4.1]{DePascale2}; see also \cite[Proposition 2.2]{circelli2023transport}, which covers the case $\nu\ll\cL$ too. We include a short proof, because we need the version for forward rays, which only requires $x\notin A_+$.

\begin{lemma}\label{lem:rays}
Let $\mathcal D=\{(x,s):x\in\Hn\setminus A_+,\ s\in S(x)\}$.
\begin{enumerate}[label=(\roman*)]
\item If $x\notin A_+$ and $x\to y$, there is exactly one geodesic from $x$ to $y$, namely $\sigma_{x,y}(t)=g(x,t\,d(x,y))$.
\item $\mathcal D$ is relatively closed in $(\Hn\setminus A_+)\times[0,\infty)$, and $g:\mathcal D\to\Hn$ is continuous.
\item If $x\notin A_+$ and $x\to y$, then $y\notin A_+$, $S(y)=\{s\ge0:\ s+d(x,y)\in S(x)\}$ and $g(y,s)=g(x,s+d(x,y))$ for every $s\in S(y)$.
\end{enumerate}
Moreover, if $\mu\ll\cL$ and $\gamma\in\Pi_1(\mu,\nu)$, then $\mu(A_+)=\nu(A_+)=0$, and for $\gamma$-a.e.\ $(x,y)$ the geodesic from $x$ to $y$ is unique.
\end{lemma}
\begin{proof}
(i) A geodesic from $x$ to $y$ exists; let $\sigma$ be any of them. By \cref{lem:curves}(iv) the point $\sigma(t)$ has distance $t\,d(x,y)$ from $x$, and by \cref{R2} it is a target of $x$. Hence $\sigma(t)=g(x,t\,d(x,y))$, and the right-hand side does not depend on $\sigma$. If $x\ne y$, this implies $x\notin L_y$, because otherwise there would be infinitely many geodesics from $x$ to $y$. If $x=y$, we obtain the constant curve. Hence the notation $\sigma_{x,y}$ agrees with that of \cref{sec:prelim}.

(ii) Let $(x_k,s_k)\in\mathcal D$ converge to $(x,s)$, with $x\notin A_+$. Since $d(x,g(x_k,s_k))\le d(x,x_k)+s_k$, the points $g(x_k,s_k)$ are bounded, hence relatively compact, because closed balls are compact. Each of their limit points $y$ satisfies $x\to y$, because the relation $\to$ is closed, and $d(x,y)=s$. Hence $s\in S(x)$ and $y=g(x,s)$. Therefore $\mathcal D$ is relatively closed, and $g(x_k,s_k)\to g(x,s)$.

(iii) Let $y_1,y_2$ be targets of $y$. By \cref{R1} they are targets of $x$, and $d(x,y_i)=d(x,y)+d(y,y_i)$. Since they are aligned from $x$, they are aligned from $y$. Hence $y\notin A_+$. Moreover, if $s\in S(y)$, then $g(y,s)$ is a target of $x$ at distance $s+d(x,y)$. Hence $s+d(x,y)\in S(x)$ and $g(y,s)=g(x,s+d(x,y))$. Conversely, let $s\geq0$ and $s+d(x,y)\in S(x)$. The points $y$ and $y'=g(x,s+d(x,y))$ are aligned from $x$, and $d(x,y)\le d(x,y')$ because $s\ge0$. By the observation after \cref{def:branch} we have $y\to y'$, and $d(y,y')=d(x,y')-d(x,y)=s$. Hence $s\in S(y)$.

We prove the last statement. By \cref{prop:branch} the set $A_+$ is Borel and $\leb{A_+}=0$, so that $\gamma(A_+\times\Hn)=\mu(A_+)=0$. By the choice of $u$ we also have $x\to y$ for $\gamma$-a.e.\ $(x,y)$. Hence for $\gamma$-a.e.\ $(x,y)$ the geodesic from $x$ to $y$ is unique by (i), and $y\notin A_+$ by (iii). Since $\nu$ is the second marginal of $\gamma$, it follows that $\nu(A_+)=\gamma(\Hn\times A_+)=0$.
\end{proof}

In the terminology of the introduction, $A_+$ is the set of the points from which two different transport rays start. Indeed, let $y_1,y_2$ be targets of $x$ which are not aligned from $x$. Both are different from $x$, and no geodesic from $x$ to one of them is contained in a geodesic from $x$ to the other, because by \cref{lem:curves}(iv) the points of a geodesic from $x$ to a target of $x$ are aligned from $x$ with that target. Conversely, if $x\notin A_+$, by \cref{lem:rays}(i) every ray which starts from $x$ is an initial arc of the forward ray from $x$, and of two such arcs one contains the other.

The next lemma shows that, if $\mu$ or $\nu$ is absolutely continuous, the measures $a_\gamma$ and $\w_\gamma$, given by \cref{eq:density} and \cref{eq:vdensity}, are well defined. As in \cref{eq:B}, $\|\w_\gamma\|$ is the total variation of $\w_\gamma$ with respect to $|\cdot|_H$. We denote by $\|\phi\|_\infty$ the maximum of $|\phi|_H$.

\begin{lemma}\label{lem:welldefined}
Let $\mu\ll\cL$ or $\nu\ll\cL$, and let $\gamma\in\Pi_1(\mu,\nu)$, so that $\int d\,d\gamma=m$. There is a Borel set $\mathcal G\subset\Hn\times\Hn$ with $\gamma(\mathcal G)=1$ such that the following holds.
\begin{enumerate}[label=(\roman*)]
\item For every $(x,y)\in\mathcal G$ there is exactly one geodesic $\sigma_{x,y}$ from $x$ to $y$, and the map $(x,y)\mapsto\sigma_{x,y}$ is continuous from $\mathcal G$ to $C([0,1],\Hn)$.
\item The integrands in \cref{eq:density} and \cref{eq:vdensity} are Borel functions of $(x,y,t)$ on $\mathcal G\times(0,1)$. The measures $a_\gamma$ and $\w_\gamma$ are well defined, finite and with compact support, $a_\gamma(\Hn)=m$, and $\|\w_\gamma\|\le m$. Moreover \cref{eq:density} holds for every bounded Borel function $\varphi$.
\end{enumerate}
\end{lemma}
\begin{proof}
Assume first that $\mu\ll\cL$, and let $\mathcal G=\{(x,y):x\notin A_+,\ x\to y\}$. This set is Borel, because $A_+$ is Borel by \cref{prop:branch} and the relation $\to$ is closed. Moreover $\gamma(\mathcal G)=1$, because $\mu(A_+)=0$ by \cref{lem:rays} and $x\to y$ for $\gamma$-a.e.\ $(x,y)$ by the choice of $u$.

Let $(x,y)\in\mathcal G$. The geodesic from $x$ to $y$ is unique by \cref{lem:rays}(i). Moreover $[0,d(x,y)]\subset S(x)$, because $S(x)$ is an interval that contains $0$ and $d(x,y)$. Hence, by \cref{lem:rays}(i) and (ii), the map $(x,y,t)\mapsto\sigma_{x,y}(t)=g(x,t\,d(x,y))$ is continuous on $\mathcal G\times[0,1]$. If $(x_k,y_k)\to(x,y)$ in $\mathcal G$, this map is uniformly continuous on the compact set $(\{(x_k,y_k):k\in\N\}\cup\{(x,y)\})\times[0,1]$, and therefore $\sigma_{x_k,y_k}\to\sigma_{x,y}$ uniformly. This proves (i).

Since $|\dot\sigma_{x,y}|_H=d(x,y)$, the integrand in \cref{eq:density} is $\varphi(\sigma_{x,y}(t))\,d(x,y)$, which is continuous on $\mathcal G\times(0,1)$ if $\varphi\in C_c(\Hn)$. Let $1\le j\le2n$. By \cref{lem:curves}(ii) the component of $\dot\sigma_{x,y}(t)$ along $X_j$ is the derivative of the $j$-th coordinate of $\sigma_{x,y}(t)$, which is smooth in $t$ by the explicit form of the geodesics starting from $0$ and by left invariance. Hence on $\mathcal G\times(0,1)$ this component is the pointwise limit, as $k\to\infty$, of the difference quotients with increment $\frac1k$, set equal to $0$ if $t+\frac1k>1$. These are Borel functions of $(x,y,t)$, and so are the limit and the integrand in \cref{eq:vdensity}.

Consider the measure $d(x,y)\,\gamma\otimes dt$ on $\mathcal G\times(0,1)$, whose mass is $\int d\,d\gamma=m<\infty$, and its image under the continuous map $(x,y,t)\mapsto\sigma_{x,y}(t)$. By Fubini's theorem the integral of a bounded Borel function $\varphi$ with respect to this image is the right-hand side of \cref{eq:density}. Hence $a_\gamma$ is well defined and coincides with this image. In particular it is a finite measure, $a_\gamma(\Hn)=m$, and \cref{eq:density} holds for every bounded Borel function $\varphi$. The integrand in \cref{eq:vdensity} is bounded by $\|\phi\|_\infty\,d(x,y)$. By Fubini's theorem the right-hand side of \cref{eq:vdensity} is well defined, linear in $\phi$, and bounded by $m\,\|\phi\|_\infty$ in absolute value. By the Riesz representation theorem $\w_\gamma$ is a well defined finite vector measure, and $\|\w_\gamma\|\le m$. Finally, every point of a geodesic from $x\in\spt\mu$ to $y\in\spt\nu$ has distance at most $\max_{\spt\mu\times\spt\nu}d$ from $\spt\mu$. Hence $a_\gamma$ and $\w_\gamma$ have compact support. This proves (ii).

If only $\nu\ll\cL$, let $\gamma^T$ be the transpose of $\gamma$, that is, its image under $(x,y)\mapsto(y,x)$. Since $d$ is symmetric, $\gamma^T\in\Pi_1(\nu,\mu)$ and $-u$ is a Kantorovich potential for $(\nu,\mu)$; moreover $y\to x$ with respect to $-u$ if and only if $x\to y$ with respect to $u$. We apply what we have proved to $(\nu,\mu)$, $\gamma^T$ and $-u$, and we let $\mathcal G$ be the set of the pairs $(x,y)$ such that $(y,x)$ belongs to the set obtained in this way. In other words, $(x,y)\in\mathcal G$ if and only if $x\to y$ and $y$ does not belong to the set $A_+$ of $-u$. Since $\sigma_{x,y}(t)=\sigma_{y,x}(1-t)$, the claims (i) and (ii) hold for $\gamma$, with $a_\gamma=a_{\gamma^T}$ and $\w_\gamma=-\w_{\gamma^T}$.
\end{proof}

\section{The secondary problem: proof of \texorpdfstring{\cref{thm:A}}{Theorem 1.1}}\label{sec:A}

In this section we prove \cref{thm:A}: \emph{Let $\mu,\nu$ be probability measures with compact support in $\Hn$, and let $\mu\ll\cL$ or $\nu\ll\cL$. Then the secondary problem \cref{eq:secondary} has a unique solution. If $\mu\ll\cL$, this solution is induced by a map.}

We assume first that $\mu\ll\cL$; the other case is considered at the end of Step 4. As we have seen in \cref{sec:prelim}, the set $\Pi_1(\mu,\nu)$ is not empty and weakly compact, and $\gamma\mapsto\int d^2\,d\gamma$ is weakly continuous on it. Hence \cref{eq:secondary} has a solution. Let $\gamma\in\Pi_2(\mu,\nu)$ be \emph{any} solution.

The proof follows the scheme of Champion and De Pascale for norms in $\R^n$, see \cite[Theorem 6.1]{ChampionDePascale1} and \cite[Theorem 5.1]{ChampionDePascale2}, which was adapted to $\Hn$ by De Pascale and Rigot. Steps 1 and 2 below follow \cite[Lemmas 4.3 and 6.2]{DePascale2}; in particular \cref{eq:mono}, for a suitable choice of $\Gamma$, is a consequence of Lemma 4.3 there. Step 3 has the same structure as the proof of \cite[Theorem 8.1]{DePascale2}, and uses a lower bound for the measure of a set of points which lie on geodesics from points of a small ball to their targets. The corresponding bound is proved in \cite[Lemma 7.1]{DePascale2}, and in \cite[Proposition 4.2]{ChampionDePascale2} for $\R^n$, for the limits of a variational approximation. Here we use the sets $\Lambda_t(A,K)$ of \cref{sec:branch}, which are defined by means of the relation $\to$ and not of the plan, and the lower bound is \cref{lem:contraction}, whose model is \cite[Proposition 5.2]{ChampionDePascale1}. Step 3 also uses the fact that the set $\Gamma$ chosen in Step 1, on which $\gamma$ is concentrated, contains only pairs $(x,y)$ with $x\notin A_+$, so that any two targets of $x$ are aligned from $x$. Such a choice is possible because $\mu(A_+)=0$, by \cref{prop:branch}. Neither \cref{lem:contraction} nor \cref{prop:branch} depends on the plan, and therefore the argument applies to every $\gamma\in\Pi_2(\mu,\nu)$. We include the proofs of Steps 1 and 2 for completeness.

\subsection*{Step 1: monotonicity}

Let $\beta(x,y)=d(x,y)^2$ if $x\to y$, and $\beta(x,y)=+\infty$ otherwise. This function is lower semicontinuous, because the relation $\to$ is closed. By the choice of $u$ we have $x\to y$ for $\gamma$-a.e.\ $(x,y)$, hence $\int\beta\,d\gamma=\int d^2\,d\gamma<\infty$. Moreover, if $\gamma'\in\Pi(\mu,\nu)$ and $\int\beta\,d\gamma'<\infty$, then $x\to y$ for $\gamma'$-a.e.\ $(x,y)$, so that $\gamma'\in\Pi_1(\mu,\nu)$ and $\int\beta\,d\gamma'=\int d^2\,d\gamma'\ge\int d^2\,d\gamma$. Therefore $\gamma$ minimises $\int\beta\,d\gamma'$ among all $\gamma'\in\Pi(\mu,\nu)$, and it is concentrated on a $\beta$-cyclically monotone Borel set \cite[Theorem 3.2]{Ambrosio2}. Since $\int\beta\,d\gamma<\infty$, we may remove a $\gamma$-negligible set and assume that $\beta$ is finite on it, that is, $x\to y$ for all its elements $(x,y)$.

By \cref{prop:branch} the set $A_+$ is Borel, and $\gamma(A_+\times\Hn)=\mu(A_+)=0$. By inner regularity there is a $\sigma$-compact set $\Gamma$ on which $\gamma$ is concentrated, such that $x\to y$ and $x\notin A_+$ for every $(x,y)\in\Gamma$, and
\begin{equation}\label{eq:cm}
    \beta(x',y')+\beta(x,y)\le\beta(x',y)+\beta(x,y')\qquad\text{for every }(x',y'),(x,y)\in\Gamma .
\end{equation}
We claim that
\begin{equation}\label{eq:mono}
    (x',y'),(x,y)\in\Gamma,\quad x'\to x\to y',\quad x\neq x'\qquad\Longrightarrow\qquad d(x',y)\ge d(x',y').
\end{equation}
Indeed, $x\to y$ because $(x,y)\in\Gamma$, so that $x'\to x\to y$ and $x'\to x\to y'$. Let $a=d(x',x)>0$, $b=d(x',y)$ and $c=d(x',y')$. By \cref{R1} we have $x'\to y$, $d(x,y)=b-a$ and $d(x,y')=c-a$, and all the terms of \cref{eq:cm} are finite. Therefore $c^2+(b-a)^2\le b^2+(c-a)^2$, that is, $ac\le ab$, and $c\le b$.

\subsection*{Step 2: density points}

For $y\in\Hn$ and $r>0$ let $\Gamma^{-1}(B(y,r))$ be the projection on the first factor of $\Gamma\cap(\Hn\times B(y,r))$. This set is $\sigma$-compact, because so are $\Gamma$ and the open balls. Let $\mathcal Q$ be a countable dense subset of $\Hn$, and let $N$ be the union, over $q\in\mathcal Q$ and rational $r>0$, of the sets of the points of $\Gamma^{-1}(B(q,r))$ which are not density points of $\Gamma^{-1}(B(q,r))$. Then $\leb N=0$ and, enlarging $N$, we may assume that it is a Borel set which is still negligible. Hence $\gamma(N\times\Hn)=\mu(N)=0$, and $\gamma$ is concentrated on the Borel set
\[
    \Gamma'=\{(x,y)\in\Gamma:\ x\notin N\}.
\]

If $(x,y)\in\Gamma'$ and $r>0$, then $x$ is a density point of $\Gamma^{-1}(B(y,r))$. To see this we choose a rational $r'\in(0,\frac r2)$ and $q\in\mathcal Q$ with $d(q,y)<r'$, so that $y\in B(q,r')\subset B(y,r)$. Then $x\in\Gamma^{-1}(B(q,r'))$, because $(x,y)\in\Gamma$. Since $x\notin N$, it is a density point of $\Gamma^{-1}(B(q,r'))$, and hence of the larger set $\Gamma^{-1}(B(y,r))$.

\subsection*{Step 3: \texorpdfstring{$\Gamma'$}{Gamma'} is a graph}

Assume by contradiction that $(x_0,y_0),(x_0,y_1)\in\Gamma'$ with $y_0\neq y_1$. Since $x_0\notin A_+$, the targets $y_0$ and $y_1$ are aligned from $x_0$. As they are different, they have different distances from $x_0$, and we may assume that $d(x_0,y_1)<d(x_0,y_0)$. The case $y_1=x_0$ is allowed. We fix $r>0$ with
\begin{equation}\label{eq:r}
    4r<d(x_0,y_0)-d(x_0,y_1),
\end{equation}
and we consider $0<\delta<r$.

Since $x_0$ is a density point of $\Gamma^{-1}(B(y_0,r))$, for $\delta$ small there is a compact set
\[
    R_\delta\subset\Gamma^{-1}(B(y_0,r))\cap B(x_0,\delta/2)\qquad\text{with}\qquad\leb{R_\delta}\ge\tfrac12\,\leb{B(x_0,\delta/2)} .
\]
Let $K=\bar B(y_0,r)$, $M=d(x_0,y_0)+2r$ and $t=\delta/(2M)$. By \cref{eq:r} we have $M>6r$, so that $0<t<\frac1{12}$. On $R_\delta\times K$ we have $d\le\frac\delta2+d(x_0,y_0)+r\le M$. If $x'\in R_\delta$, $z_0\in K$ and $z\in Z_t(x',z_0)$, then $d(x_0,z)<\frac\delta2+tM=\delta$; hence $\Lambda_t(R_\delta,K)\subset B(x_0,\delta)$. Every point $x'\in R_\delta$ has a target in $K$, because there is $y'\in B(y_0,r)$ with $(x',y')\in\Gamma$. By \cref{lem:contraction}
\[
    \leb{\Lambda_t(R_\delta,K)}\ge\tfrac12(1-t)^{2n+3}\,\leb{B(x_0,\delta/2)}=(1-t)^{2n+3}\,2^{-2n-3}\,\leb{B(x_0,\delta)} .
\]
Since $1-t>\frac{11}{12}$, the right-hand side is at least $(\frac{11}{12})^{2n+3}\,2^{-2n-3}\,\leb{B(x_0,\delta)}$, that is, a fraction of $\leb{B(x_0,\delta)}$ which does not depend on $\delta$. On the other hand $x_0$ is a density point of $\Gamma^{-1}(B(y_1,r))$, so that the part of $B(x_0,\delta)$ outside this set is an arbitrarily small fraction of $B(x_0,\delta)$ as $\delta\to0$. Hence, for $\delta$ small, there is a point $x\in\Lambda_t(R_\delta,K)\cap\Gamma^{-1}(B(y_1,r))$.

By the definition of $\Gamma^{-1}(B(y_1,r))$ there is $y\in B(y_1,r)$ such that $(x,y)\in\Gamma$. By the definition of $\Lambda_t(R_\delta,K)$ and by \cref{R2} there are $x'\in R_\delta$ and $z_0\in K$ such that $x'\to x\to z_0$ and $d(x',x)=t\,d(x',z_0)\le tM=\frac\delta2$. The pair $(x',z_0)$ need not belong to $\Gamma$, but since $x'\in\Gamma^{-1}(B(y_0,r))$ there is also $y'\in B(y_0,r)$ such that $(x',y')\in\Gamma$. We want to apply \cref{eq:mono} to $(x',y')$ and $(x,y)$.

We have $x\ne x'$, because $d(x',z_0)\ge d(x_0,y_0)-r-\frac\delta2>0$ and $t>0$. The points $x$ and $y'$ are targets of $x'$, and $x'\notin A_+$ by the choice of $\Gamma$. Hence they are aligned from $x'$. Moreover
\begin{equation}\label{eq:far}
    d(x',y')>d(x_0,y_0)-r-\tfrac\delta2>\tfrac\delta2\ge d(x',x),
\end{equation}
where the second inequality holds because $d(x_0,y_0)>4r$ by \cref{eq:r} and $\delta<r$. By the observation after \cref{def:branch} we conclude that $x'\to x\to y'$. Now \cref{eq:mono} gives $d(x',y)\ge d(x',y')$. On the other hand $d(x',y)<d(x_0,y_1)+r+\frac\delta2$. Together with \cref{eq:far} this yields
\[
    d(x_0,y_0)-d(x_0,y_1)<2r+\delta<3r,
\]
which contradicts \cref{eq:r}.

\subsection*{Step 4: conclusion}

By Steps 2 and 3, $\gamma$ is concentrated on the Borel set $\Gamma'$, which is a graph. Hence $\gamma$ is induced by a map, by \cite[Proposition 2.1]{Ambrosio3} applied in a closed Euclidean ball containing the two supports. This holds for every $\gamma\in\Pi_2(\mu,\nu)$.

Let now $\gamma_1,\gamma_2\in\Pi_2(\mu,\nu)$. Then $\frac12(\gamma_1+\gamma_2)\in\Pi_2(\mu,\nu)$, because $\Pi_1(\mu,\nu)$ is convex and the functional is linear. Therefore $\frac12(\gamma_1+\gamma_2)=(\mathrm{id}\times T)_\#\mu$ for some Borel map $T$. Since $\gamma_i\le\gamma_1+\gamma_2$, we have $y=T(x)$ for $\gamma_i$-a.e.\ $(x,y)$, and the first marginal of $\gamma_i$ is $\mu$. Hence $\gamma_i=(\mathrm{id}\times T)_\#\mu$ for $i=1,2$, and $\gamma_1=\gamma_2$.

If only $\nu\ll\cL$, we exchange the marginals. Since $d$ is symmetric, the transposition of plans is a bijection from $\Pi_1(\mu,\nu)$ onto $\Pi_1(\nu,\mu)$, and it does not change the integral of $d^2$. Hence $\Pi_2(\mu,\nu)$ has only one element, because so has $\Pi_2(\nu,\mu)$. This proves \cref{thm:A}. \qed

\begin{remark}\label{rem:phi}
\Cref{thm:A} remains true if $d^2$ is replaced in \cref{eq:secondary} by $h(d)$, where $h:[0,\infty)\to\R$ is continuous and strictly convex. The proof is the same, except for two points of Step 1.

First, \cite[Theorem 3.2]{Ambrosio2} is stated for costs with values in $[0,+\infty]$, whereas $h$ may take negative values. Let $D$ be the maximum of $d$ on the compact set $\spt\mu\times\spt\nu$. Every plan in $\Pi(\mu,\nu)$ is a probability measure concentrated on this set. Hence, if we subtract from $h$ the constant $\min_{[0,D]}h$, the solutions do not change, and $h$ remains continuous and strictly convex. We may therefore assume that $h\ge0$ on $[0,D]$. We now define $\beta$ only on $\spt\mu\times\spt\nu$, by $\beta(x,y)=h(d(x,y))$ if $x\to y$, and $\beta(x,y)=+\infty$ otherwise. This function is lower semicontinuous, as before, and it has values in $[0,+\infty]$. We apply the theorem on $\spt\mu\times\spt\nu$, and we proceed as in Step 1. The set $\Gamma$ obtained in this way is contained in $\spt\mu\times\spt\nu$, so that $\beta$ is defined at the four pairs which appear in \cref{eq:cm}.

Second, in the proof of \cref{eq:mono} the inequality \cref{eq:cm} becomes $h(c)-h(c-a)\le h(b)-h(b-a)$ with $a>0$, and this is false if $b<c$, by strict convexity. Hence $c\le b$, as before.

In $\R^n$, for the distance induced by a norm which satisfies suitable assumptions of regularity and uniform convexity, the corresponding statement is \cite[Theorem 7.2]{Ambrosio2}. There $\mu$ is absolutely continuous, $\mu$ and $\nu$ have finite first moments, $h$ is strictly convex and bounded from below, and the minimum in the secondary problem is finite. For an arbitrary norm in $\R^n$ and an absolutely continuous $\mu$, the existence of an optimal map is deduced in \cite{ChenLiuYang} from the secondary problem with a strictly convex cost.
\end{remark}

\section{Uniqueness of the transport density: proof of \texorpdfstring{\cref{thm:B}}{Theorem 1.2}}\label{sec:B}

In this section we prove \cref{thm:B}: \emph{Let $\mu,\nu$ be probability measures with compact support in $\Hn$, and let $\mu\ll\cL$ or $\nu\ll\cL$. Then the measures $a_\gamma$ and $\w_\gamma$ are independent of the choice of $\gamma\in\Pi_1(\mu,\nu)$.}

We may assume that $\mu\ll\cL$. To see this, suppose that only $\nu\ll\cL$, and for $\gamma\in\Pi_1(\mu,\nu)$ let $\gamma^T$ be the transpose of $\gamma$, as in the proof of \cref{lem:welldefined}. Since $d$ is symmetric, $\gamma\mapsto\gamma^T$ is a bijection from $\Pi_1(\mu,\nu)$ onto $\Pi_1(\nu,\mu)$. Moreover $-u$ is a Kantorovich potential for $(\nu,\mu)$, and $y\to x$ with respect to $-u$ if and only if $x\to y$ with respect to $u$. In the proof of \cref{lem:welldefined} we have seen that $a_\gamma=a_{\gamma^T}$ and $\w_\gamma=-\w_{\gamma^T}$. Hence it is enough to prove the theorem for the pair $(\nu,\mu)$, whose first marginal is absolutely continuous, and the potential $-u$. After this exchange the set $A_+$, the sets $S(x)$, the map $g$ and the function $U_\varphi$ defined below are those of $-u$, and $\mu$ and $\nu$ are interchanged in \cref{eq:formula}.

Let $\varphi:\Hn\to\R$ be continuous with compact support. With the notation of \cref{lem:rays}, we define
\begin{equation}\label{eq:Phi}
    U_\varphi(x)=\int_{S(x)}\varphi(g(x,s))\,ds,\qquad x\in\Hn\setminus A_+ .
\end{equation}
In other words, $U_\varphi(x)$ is the integral of $\varphi$ along the \emph{whole} forward ray from $x$. The function $U_\varphi$ depends also on $u$, although this does not appear in the notation. In the next lemma $\|\varphi\|_\infty$ is the maximum of $|\varphi|$, and the diameter is computed with respect to $d$, with $\diam\emptyset=0$. The lemma holds for every function $u$ which is 1-Lipschitz with respect to $d$, and it does not require $\mu\ll\cL$.

\begin{lemma}\label{lem:Phi}
The function $U_\varphi$ is Borel on $\Hn\setminus A_+$, and $|U_\varphi|\le\|\varphi\|_\infty\diam(\spt\varphi)$. If $x\notin A_+$ and $x\to y$, then $y\notin A_+$ and
\begin{equation}\label{eq:cocycle}
    U_\varphi(x)-U_\varphi(y)=d(x,y)\int_0^1\varphi(\sigma_{x,y}(t))\,dt .
\end{equation}
\end{lemma}
\begin{proof}
Let $x\notin A_+$. By \cref{eq:isometry} the function $s\mapsto\varphi(g(x,s))$ is continuous on $S(x)$, and the set of the $s\in S(x)$ such that $g(x,s)\in\spt\varphi$ has diameter at most $\diam(\spt\varphi)$. Hence this set is contained in an interval of length $\diam(\spt\varphi)$. Therefore the integral in \cref{eq:Phi} is well defined and satisfies the bound, also when $S(x)$ is unbounded.

By \cref{lem:rays}(ii) the function which equals $\varphi(g(x,s))$ on $\mathcal D$ and $0$ elsewhere is Borel on $(\Hn\setminus A_+)\times[0,\infty)$. We apply Tonelli's theorem to its positive and to its negative part. By the bound above both integrals with respect to $s$ are finite for every $x\in\Hn\setminus A_+$, hence $U_\varphi$ is Borel on $\Hn\setminus A_+$.

Let $x\notin A_+$ and $x\to y$. By \cref{lem:rays}(iii) we have $y\notin A_+$ and
\[
    U_\varphi(y)=\int_{S(y)}\varphi(g(x,s+d(x,y)))\,ds=\int_{S(x)\cap[d(x,y),\infty)}\varphi(g(x,s))\,ds .
\]
The integrals which define $U_\varphi(x)$ and $U_\varphi(y)$ are finite, and $[0,d(x,y)]\subset S(x)$, because $S(x)$ is an interval that contains $0$ and $d(x,y)$. Therefore
\[
    U_\varphi(x)-U_\varphi(y)=\int_0^{d(x,y)}\varphi(g(x,s))\,ds .
\]
If $y\neq x$, the change of variable $s=t\,d(x,y)$ and \cref{lem:rays}(i) give \cref{eq:cocycle}. If $y=x$, both sides of \cref{eq:cocycle} are $0$.
\end{proof}

Since $A_+$ is Borel by \cref{prop:branch}, the function $U_\varphi$, extended by $0$ on $A_+$, is bounded and Borel on $\Hn$. In particular it can be integrated with respect to $\nu$, which may be singular.

\begin{proof}[Proof of \cref{thm:B}]
Let $\mu\ll\cL$ and $\gamma\in\Pi_1(\mu,\nu)$. By \cref{lem:rays} we have $\mu(A_+)=\nu(A_+)=0$. Hence $x\notin A_+$ for $\gamma$-a.e.\ $(x,y)$. Moreover, since $\gamma\in\Pi_1(\mu,\nu)$, by the choice of $u$ we have $x\to y$ for $\gamma$-a.e.\ $(x,y)$. Therefore \cref{eq:cocycle} holds for $\gamma$-a.e.\ $(x,y)$. Its right-hand side is the inner integral in \cref{eq:density}, because $|\dot\sigma_{x,y}|_H=d(x,y)$. Since $U_\varphi$, extended by $0$ on $A_+$, is bounded and Borel, and the marginals of $\gamma$ are $\mu$ and $\nu$, we may integrate \cref{eq:cocycle} with respect to $\gamma$ term by term, and we obtain
\begin{equation}\label{eq:formula}
    \int\varphi\,da_\gamma=\int U_\varphi\,d\mu-\int U_\varphi\,d\nu .
\end{equation}
The values assigned to $U_\varphi$ on $A_+$ do not matter in these integrals, because $\mu(A_+)=\nu(A_+)=0$. The right-hand side does not depend on $\gamma$, because $U_\varphi$ depends only on $\varphi$ and $u$, and $u$ is the same for all the plans in $\Pi_1(\mu,\nu)$. Since a finite measure on $\Hn$ is determined by the integrals of the functions in $C_c(\Hn)$, neither does $a_\gamma$.

It remains to consider $\w_\gamma$. If $x\to y$, $x\ne y$ and $\sigma$ is a geodesic from $x$ to $y$, then for every $t\in(0,1)$ the function $u$ is Pansu-differentiable at $\sigma(t)$, and
\[
    \dot\sigma(t)=-d(x,y)\,\nabla_Hu(\sigma(t)),
\]
see \cite[Proposition 3.3]{Circelli1}. Indeed, let $z=\sigma(t)$. By the explicit form of the geodesics $z\notin L_x\cup L_y$, because $0<t<1$, and hence $d(x,\cdot)$ and $d(\cdot,y)$ are smooth near $z$. We have $u(x)-d(x,\cdot)\le u\le u(y)+d(\cdot,y)$, with equalities at $z$ by \cref{R2}. By \cite[Lemma 3.4]{Circelli1} both bounds have horizontal gradient $-\dot\sigma(t)/d(x,y)$ at $z$, so that they have the same first-order expansion there, and so does $u$. Let $E$ be the set of the points where $u$ is Pansu-differentiable. This set is Borel. Indeed, $x\in E$ if and only if for every rational $\eps>0$ there are $p\in\mathbb Q^{2n}$ and a rational $r>0$ such that
\[
    \Bigl|u(x\cdot h)-u(x)-\sum_{j=1}^{2n}p_jh_j\Bigr|\le\eps\,d(0,h)\qquad\text{whenever }d(0,h)\le r .
\]
The ``only if'' part follows from the inequality $|\pr(h)|\le d(0,h)$, if we approximate the components of $\nabla_Hu(x)$ with rational numbers. For the ``if'' part we observe that $d(0,h)=|\pr(h)|$ when $h_{2n+1}=0$, because $t\mapsto th$ is then a horizontal curve of length $|\pr(h)|$ and the opposite inequality is \cref{lem:curves}(ii). Therefore the vectors $p$ corresponding to $\eps$ and $\eps'$ differ at most by $\eps+\eps'$. Hence they converge as $\eps\to0$, and their limit satisfies the definition of Pansu-differentiability at $x$. For fixed $\eps$, $p$ and $r$ the condition defines a closed set of points $x$, because $u$ is continuous. Therefore $E$ is Borel. On $E$ the components of $\nabla_Hu$ are pointwise limits of difference quotients of $u$, hence they are Borel functions, and $|\nabla_Hu|_H\le1$ because $u$ is 1-Lipschitz. We set $\nabla_Hu=0$ on $\Hn\setminus E$.

By \cref{lem:welldefined}(ii) we may use \cref{eq:density} with $\varphi$ equal to the characteristic function of $\Hn\setminus E$. For $\gamma$-a.e.\ $(x,y)$ the inner integral is $0$: if $x\ne y$, then $\sigma_{x,y}(t)\in E$ for every $t\in(0,1)$, and if $x=y$, then $\dot\sigma_{x,y}=0$. Hence $a_\gamma(\Hn\setminus E)=0$. Let now $\phi\in C_c(\Hn,H\Hn)$. The function $\langle\phi,\nabla_Hu\rangle_H$ is bounded and Borel, and by \cref{eq:vdensity} and \cref{eq:density}
\[
    \int\phi\cdot d\w_\gamma=-\int\left(\int_0^1\langle\phi,\nabla_Hu\rangle_H(\sigma_{x,y}(t))\,d(x,y)\,dt\right)d\gamma(x,y)=-\int\langle\phi,\nabla_Hu\rangle_H\,da_\gamma .
\]
Thus $\w_\gamma=-(\nabla_Hu)\,a_\gamma$, which is \cite[Proposition 4.2]{Circelli1}. Since $u$ and $a_\gamma$ do not depend on $\gamma$, neither does $\w_\gamma$.
\end{proof}

\begin{remark}
It is essential that $U_\varphi$ is computed starting from $x$ and going forward to the \emph{end} of the ray. Several forward rays may have the same final point $b=g(x,\max S(x))$, when $S(x)$ is bounded, and $\nu$ may have an atom at $b$. By \cref{lem:rays}(iii), $b\notin A_+$ and $S(b)=\{0\}$, so that $U_\varphi(b)=0$ whatever ray one considers. An integral computed backwards from $b$, along the points $z$ with $z\to b$, would in general not be well defined, because these points may lie on several rays.
\end{remark}

\section{The Beckmann problem: proof of \texorpdfstring{\cref{thm:C}}{Theorem 1.3}}\label{sec:C}

In this section we prove \cref{thm:C}: \emph{Let $\mu,\nu$ be probability measures with compact support in $\Hn$, and let $\mu\ll\cL$ or $\nu\ll\cL$. Then \cref{eq:B} has a unique solution, namely $\w=\w_\gamma$ for any $\gamma\in\Pi_1(\mu,\nu)$.}

A horizontal vector measure is a measure $\w=\sum_{j=1}^{2n}\w_jX_j$, where the $\w_j$ are finite signed measures. We denote by $|\w|$ its total variation measure with respect to $|\cdot|_H$, so that $\|\w\|=|\w|(\Hn)$, and $\int\phi\cdot d\w=\sum_j\int\phi_j\,d\w_j$ for $\phi=\sum_j\phi_jX_j$. If $\w$ has compact support, the equation $\divH\w=\mu-\nu$ means that $-\int\nabla_H\varphi\cdot d\w=\int\varphi\,d(\mu-\nu)$ for every $\varphi\in C^\infty(\Hn)$.

The minimum in \cref{eq:B} is the number $m$ of \cref{eq:MK}, and it is attained by $\w_\gamma$ for every $\gamma\in\Pi_1(\mu,\nu)$, see \cite[Theorem 4.4 and its proof]{Circelli1}. We include the argument. Let $\gamma\in\Pi_1(\mu,\nu)$ and $\varphi\in C^\infty(\Hn)$. The derivative of $t\mapsto\varphi(\sigma_{x,y}(t))$ is $\langle\nabla_H\varphi(\sigma_{x,y}(t)),\dot\sigma_{x,y}(t)\rangle_H$. We apply \cref{eq:vdensity} to the product of $\nabla_H\varphi$ and a cut-off function which equals $1$ on a ball containing all the geodesics between points of $\spt\mu$ and of $\spt\nu$. This ball contains also the support of $\w_\gamma$, and we obtain
\[
    -\int\nabla_H\varphi\cdot d\w_\gamma=\int\bigl(\varphi(x)-\varphi(y)\bigr)\,d\gamma(x,y)=\int\varphi\,d(\mu-\nu),
\]
that is, $\divH\w_\gamma=\mu-\nu$. Moreover $\|\w_\gamma\|\le m$ by \cref{lem:welldefined}(ii). It remains to show that $\|\w\|\ge m$ for every compactly supported horizontal vector measure $\w$ with $\divH\w=\mu-\nu$. This is done in Step 1.

By \cref{thm:B} the measure $\w_\gamma$ is the same for every $\gamma\in\Pi_1(\mu,\nu)$. Hence the proof of \cref{thm:C} is complete if we show that every solution of \cref{eq:B} has the form $\w_\gamma$ for some $\gamma\in\Pi_1(\mu,\nu)$. Steps 1--3 below adapt to vector measures the regularisation argument in the proof of \cite[Theorem 5.14]{Circelli1}; the characterisation of the probability measures $Q$ on curves which minimise the average length $\int\ell\,dQ$ under the constraints $(e_0)_\#Q=\mu$ and $(e_1)_\#Q=\nu$ is proved in Step 3 in the form that we need, see also \cite[Theorem 4.7]{Circelli1}. The convergence of the vector measures, which is proved in Step 4, is not contained in these theorems. In $\R^n$ it is known that every solution is the vector transport density of an optimal plan, see \cite[Remark 4.4]{Ambrosio3} and \cite[Theorem 2.2]{SantambrogioDM}; the counterpart of Step 4 is \cite[Proposition 1.1, last statement]{SantambrogioDM}.

\subsection*{Step 1: regularisation}

Let $\rho\in C_c^\infty(B(0,1))$ be non-negative with $\int\rho\,dx=1$, and for $\eps>0$ let
\[
    \rho_\eps(x)=\eps^{-2n-2}\rho(\delta_{1/\eps}(x)).
\]
Then $\int\rho_\eps\,dx=1$, and $\rho_\eps=0$ outside $B(0,\eps)$. For a finite measure $\lambda$ with compact support, possibly signed, let $\rho_\eps*\lambda(x)=\int\rho_\eps(x\cdot y^{-1})\,d\lambda(y)$. It is a smooth function, and its support is contained in the compact set $\bar B(0,\eps)\cdot\spt\lambda$. For $\psi\in C(\Hn)$ we have
\begin{equation}\label{eq:adjoint}
    \int\psi\,(\rho_\eps*\lambda)\,dx=\int P_\eps\psi\,d\lambda,\qquad P_\eps\psi(y)=\int\rho_\eps(z)\,\psi(z\cdot y)\,dz ,
\end{equation}
by Fubini's theorem and the substitution $x=z\cdot y$, which preserves the Lebesgue measure. If $\psi$ is smooth, so is $P_\eps\psi$, and $X_j(P_\eps\psi)=P_\eps(X_j\psi)$ for $1\le j\le2n$, because $X_j$ is left-invariant and therefore commutes with the left translation $y\mapsto z\cdot y$. Moreover $P_\eps\psi\to\psi$ locally uniformly as $\eps\to0$ for every $\psi\in C(\Hn)$, because $(z,y)\mapsto\psi(z\cdot y)$ is uniformly continuous on compact sets and $\rho_\eps=0$ outside $B(0,\eps)$.

We can now complete the proof that the minimum in \cref{eq:B} is $m$. Let $\w$ be a compactly supported horizontal vector measure with $\divH\w=\mu-\nu$. The function $P_\eps u$ is smooth, because $P_\eps u(y)=\int\rho_\eps(z\cdot y^{-1})\,u(z)\,dz$. It is 1-Lipschitz with respect to $d$, because $u$ is 1-Lipschitz and $d(z\cdot y,z\cdot y')=d(y,y')$. Hence $|\nabla_HP_\eps u|_H\le1$, and
\[
    \int P_\eps u\,d(\mu-\nu)=-\int\nabla_H(P_\eps u)\cdot d\w\le\|\w\| .
\]
As $\eps\to0$ the left-hand side converges to $\int u\,d(\mu-\nu)=\int(u(x)-u(y))\,d\gamma(x,y)=m$, where $\gamma\in\Pi_1(\mu,\nu)$. Hence $\|\w\|\ge m$.

From now on $\w$ is a solution of \cref{eq:B}, so that $\|\w\|=m$. Let $\w^\eps=\sum_j(\rho_\eps*\w_j)X_j$, $\mu^\eps=\rho_\eps*\mu$ and $\nu^\eps=\rho_\eps*\nu$. We claim that
\begin{equation}\label{eq:reg}
    \divH\w^\eps=\mu^\eps-\nu^\eps,\quad\ \int|\w^\eps|_H\,dx\le\|\w\|=m,\quad\ \w^\eps\,dx\weakto\w,\quad \mu^\eps\,dx\weakto\mu,\quad\nu^\eps\,dx\weakto\nu .
\end{equation}
For the first relation, let $\varphi\in C^\infty(\Hn)$. Then $P_\eps\varphi$ is smooth, and by \cref{eq:adjoint}
\begin{align*}
    -\int\langle\nabla_H\varphi,\w^\eps\rangle_H\,dx&=-\sum_{j=1}^{2n}\int P_\eps(X_j\varphi)\,d\w_j=-\sum_{j=1}^{2n}\int X_j(P_\eps\varphi)\,d\w_j\\
    &=\int P_\eps\varphi\,d(\mu-\nu)=\int\varphi\,(\mu^\eps-\nu^\eps)\,dx .
\end{align*}
For the second one, let $\w=\xi\,|\w|$ with $|\xi|_H=1$. Then $|\w^\eps(x)|_H\le\int\rho_\eps(x\cdot y^{-1})\,d|\w|(y)$, and by \cref{eq:adjoint} with $\psi=1$ and $\lambda=|\w|$ we get $\int|\w^\eps|_H\,dx\le\|\w\|=m$. The convergences follow from \cref{eq:adjoint}, because $P_\eps\psi\to\psi$ uniformly on the compact set $\spt\w\cup\spt\mu\cup\spt\nu$ for every $\psi\in C(\Hn)$.

Let $O$ be a closed ball whose interior contains the supports of $\w^\eps$, $\mu^\eps$ and $\nu^\eps$ for every $\eps\in(0,1)$. Such a ball exists: for $\eps<1$ these supports are contained in $\bar B(0,1)\cdot(\spt\w\cup\spt\mu\cup\spt\nu)$, which is compact.

\subsection*{The functionals \texorpdfstring{$F_\phi$}{F}}

The space $C([0,1],O)$ is endowed with the uniform convergence. For $k>0$ let $\mathcal S_k$ be the set of the curves in $C([0,1],O)$ which are $k$-Lipschitz with respect to $d$. It is compact by the Ascoli--Arzel\`a theorem, and by \cref{lem:curves}(iii) its elements are horizontal curves with $|\dot\sigma|_H\le k$ a.e. For $\phi\in C_c(\Hn,H\Hn)$ let
\[
    F_\phi(\sigma)=\int_0^1\langle\phi(\sigma(t)),\dot\sigma(t)\rangle_H\,dt\qquad\text{if }\sigma\in\bigcup_{k>0}\mathcal S_k,
\]
and $F_\phi(\sigma)=0$ for the other curves of $C([0,1],O)$. Then $|F_\phi|\le\|\phi\|_\infty\,\ell$ by \cref{lem:curves}(iii). If $\sigma\in\bigcup_k\mathcal S_k$ and $s:[0,1]\to[0,1]$ is Lipschitz, non-decreasing and surjective, then $\sigma\circ s\in\bigcup_k\mathcal S_k$ and $F_\phi(\sigma\circ s)=F_\phi(\sigma)$, by the chain rule and a change of variables.

The restriction of $F_\phi$ to $\mathcal S_k$ is continuous. Indeed, let $\sigma_i\to\sigma$ uniformly, with $\sigma_i,\sigma\in\mathcal S_k$, and let $\phi=\sum_j\phi_jX_j$. By \cref{lem:curves}(ii) the $j$-th component of $\dot\sigma_i$ is the derivative of the $j$-th coordinate of $\sigma_i$. It is bounded by $k$, and the coordinates converge uniformly. Hence it converges to the $j$-th component of $\dot\sigma$ weakly-$*$ in $L^\infty(0,1)$, while $\phi_j(\sigma_i)\to\phi_j(\sigma)$ uniformly. Therefore $F_\phi(\sigma_i)\to F_\phi(\sigma)$. Since the sets $\mathcal S_k$ are closed and $\bigcup_{k>0}\mathcal S_k$ is the union of those with $k\in\N$, $F_\phi$ is a Borel function on $C([0,1],O)$. By \cref{lem:curves}(i) the function $\ell$ is lower semicontinuous, and in particular Borel, on the same space.

\subsection*{Step 2: the flow}

Let $\eps\in(0,1)$. For $t\in[0,1]$ let
\[
    \lambda^\eps_t=(1-t)\mu^\eps+t\nu^\eps+\eps,\qquad v^\eps_t=\frac{\w^\eps}{\lambda^\eps_t}.
\]
The horizontal vector field $v^\eps_t$ is smooth in $(t,x)$, because $\lambda^\eps_t\ge\eps>0$, and its support is contained in $\spt\w^\eps$, and hence in the interior of $O$. If $W=\sum_jW_jX_j$ is a smooth horizontal vector field with compact support, then $\langle\nabla_H\varphi,W\rangle_H=\sum_jW_jX_j\varphi$ is the Euclidean scalar product of the Euclidean gradient of $\varphi$ and $W$, for every $\varphi\in C^\infty(\Hn)$. Hence, integrating by parts, we see that $\divH W$ is the Euclidean divergence of $W$. By \cref{eq:reg}
\[
    \partial_t\lambda_t^\eps+\operatorname{div}(\lambda_t^\eps v^\eps_t)=\nu^\eps-\mu^\eps+\divH\w^\eps=0 .
\]
Let $\Psi^\eps_t$, $t\in[0,1]$, be the flow of $v^\eps_t$, with $\Psi^\eps_0(x)=x$. Since the field is smooth with compact support, the flow is well defined and it consists of diffeomorphisms of $\R^{2n+1}$. They leave the points outside $\spt\w^\eps$ fixed, and therefore they map $O$ onto itself. By Liouville's formula and the continuity equation above, the derivative with respect to $t$ of $\lambda^\eps_t(\Psi^\eps_t(x))\det D\Psi^\eps_t(x)$ is
\[
    \bigl(\partial_t\lambda^\eps_t+\operatorname{div}(\lambda^\eps_tv^\eps_t)\bigr)(\Psi^\eps_t(x))\,\det D\Psi^\eps_t(x)=0 .
\]
Hence $\lambda^\eps_t(\Psi^\eps_t(x))\det D\Psi^\eps_t(x)=\lambda^\eps_0(x)$, and since $\Psi^\eps_t$ maps $O$ onto itself, a change of variables gives
\begin{equation*}
    (\Psi_t^\eps)_\#(\lambda_0^\eps\cL\res O)=\lambda_t^\eps\cL\res O\qquad\text{for every }t\in[0,1].
\end{equation*}

For every $x\in O$ the curve $\Psi^\eps_\cdot(x)$ is smooth, horizontal and contained in $O$, with length $l(x)=\int_0^1|v^\eps_t(\Psi^\eps_t(x))|_H\,dt$. We reparametrise it with constant speed. If $l(x)>0$, let
\[
    s_x(t)=\frac1{l(x)}\int_0^t|v^\eps_\tau(\Psi^\eps_\tau(x))|_H\,d\tau .
\]
This function is Lipschitz, non-decreasing and maps $[0,1]$ onto itself. It need not be injective, but if $s_x(t_1)=s_x(t_2)$, then the velocity of $\Psi^\eps_\cdot(x)$ vanishes between $t_1$ and $t_2$, and $\Psi^\eps_{t_1}(x)=\Psi^\eps_{t_2}(x)$. Hence there is exactly one curve $\Sigma^\eps(x):[0,1]\to O$ such that
\[
    \Sigma^\eps(x)(s_x(t))=\Psi^\eps_t(x)\qquad\text{for every }t\in[0,1].
\]
By \cref{eq:arc} it is $l(x)$-Lipschitz with respect to $d$. If $l(x)=0$, the curve $\Psi^\eps_\cdot(x)$ is constant, and we set $\Sigma^\eps(x)(t)=x$ for every $t$. In both cases $\Sigma^\eps(x)$ goes from $x$ to $\Psi^\eps_1(x)$. Moreover, by \cref{lem:curves}(i) and (iii) and by the invariance of $F_\phi$,
\begin{equation*}
    \ell(\Sigma^\eps(x))=\ell(\Psi^\eps_\cdot(x))=l(x),\qquad F_\phi(\Sigma^\eps(x))=F_\phi(\Psi^\eps_\cdot(x)).
\end{equation*}
In particular every curve $\sigma\in\Sigma^\eps(O)$ is $\ell(\sigma)$-Lipschitz with respect to $d$.

The map $\Sigma^\eps:O\to C([0,1],O)$ is continuous. Indeed, $l$ is a continuous function of $x$. Let $x_i\to x$ in $O$. If $l(x)=0$, then $\Sigma^\eps(x)\equiv x$. The curve $\Sigma^\eps(x_i)$ starts from $x_i$ and it is $l(x_i)$-Lipschitz with respect to $d$, so that its uniform distance from $x$ is at most $d(x_i,x)+l(x_i)\to0$. If $l(x)>0$, then $l(x_i)>0$ for $i$ large, and the curves $\Sigma^\eps(x_i)$ are equi-Lipschitz, hence relatively compact. Since $s_{x_i}\to s_x$ uniformly, any uniform limit $\sigma$ of a subsequence satisfies $\sigma(s_x(t))=\Psi^\eps_t(x)$ for every $t\in[0,1]$, that is, $\sigma=\Sigma^\eps(x)$. Hence $\Sigma^\eps(x_i)\to\Sigma^\eps(x)$.

We define $Q_\eps=\alpha_\eps\,\Sigma^\eps_\#(\lambda_0^\eps\cL\res O)$, where $\alpha_\eps=(1+\eps\leb O)^{-1}$. Since $\mu^\eps$ has integral $1$ and its support is contained in $O$, $Q_\eps$ is a probability measure on $C([0,1],O)$. It is concentrated on the compact set $\Sigma^\eps(O)$. The curve $\Sigma^\eps(x)$ goes from $x$ to $\Psi^\eps_1(x)$, and $\alpha_\eps\to1$ as $\eps\to0$, so that by \cref{eq:reg}
\begin{equation}\label{eq:ends}
    (e_0)_\#Q_\eps=\alpha_\eps\lambda^\eps_0\cL\res O\weakto\mu,\qquad (e_1)_\#Q_\eps=\alpha_\eps\lambda^\eps_1\cL\res O\weakto\nu .
\end{equation}
Let $\phi\in C_c(\Hn,H\Hn)$. By Fubini's theorem
\[
    \int F_\phi\,dQ_\eps=\alpha_\eps\int_O F_\phi(\Psi^\eps_\cdot(x))\,\lambda^\eps_0(x)\,dx=\alpha_\eps\int_0^1\!\!\int_O\langle\phi,v^\eps_t\rangle_H(\Psi^\eps_t(x))\,\lambda^\eps_0(x)\,dx\,dt .
\]
In this formula $t$ is the time of the flow, and not the parameter of the curve $\Sigma^\eps(x)$. The image of $\lambda^\eps_0\cL\res O$ under $\Psi^\eps_t$ is $\lambda^\eps_t\cL\res O$, and $\lambda^\eps_tv^\eps_t=\w^\eps$. The same computation applies to $\ell$, with $|v^\eps_t|_H$ in place of $\langle\phi,v^\eps_t\rangle_H$. Since $\alpha_\eps\le1$, by \cref{eq:reg} we obtain
\begin{align}
    \int F_\phi\,dQ_\eps&=\alpha_\eps\int_0^1\!\!\int_O\langle\phi,v^\eps_t\rangle_H\,\lambda^\eps_t\,dx\,dt=\alpha_\eps\int\langle\phi,\w^\eps\rangle_H\,dx,\label{eq:Fphi}\\
    \int\ell\,dQ_\eps&=\alpha_\eps\int|\w^\eps|_H\,dx\le m.\label{eq:lenQ}
\end{align}

\subsection*{Step 3: compactness}

For $Q_\eps$-a.e.\ curve $\sigma$ we know that $\sigma$ is $\ell(\sigma)$-Lipschitz with respect to $d$. Hence, if such a curve does not belong to $\mathcal S_k$, its length is greater than $k$, and by \cref{eq:lenQ}
\[
    Q_\eps(C([0,1],O)\setminus\mathcal S_k)\le\frac1k\int\ell\,dQ_\eps\le\frac mk .
\]
The sets $\mathcal S_k$ are compact. By Prokhorov's theorem there are a sequence $\eps_i\to0$ and a probability measure $Q$ on $C([0,1],O)$ such that $Q_{\eps_i}\weakto Q$. Since $\mathcal S_k$ is closed, $Q(\mathcal S_k)\ge\limsup_iQ_{\eps_i}(\mathcal S_k)\ge1-\frac mk$, and therefore $Q(\bigcup_k\mathcal S_k)=1$. The maps $e_0$ and $e_1$ are continuous, so that by \cref{eq:ends} the measure $\gamma:=(e_0,e_1)_\#Q$ belongs to $\Pi(\mu,\nu)$.

By \cref{lem:curves}(i) we have $\ell(\sigma)\ge d(\sigma(0),\sigma(1))$ for every $\sigma$, and $\ell$ is non-negative and lower semicontinuous with respect to uniform convergence. Hence
\begin{equation}\label{eq:chain}
    m\le\int d\,d\gamma\le\int\ell\,dQ\le\liminf_i\int\ell\,dQ_{\eps_i}\le\limsup_i\int\ell\,dQ_{\eps_i}\le m ,
\end{equation}
where the last inequality is \cref{eq:lenQ}. Therefore all these inequalities are equalities. In particular $\gamma\in\Pi_1(\mu,\nu)$, and $\ell(\sigma)=d(\sigma(0),\sigma(1))$ for $Q$-a.e.\ $\sigma$, because $\ell(\sigma)-d(\sigma(0),\sigma(1))$ is non-negative and its integral is $0$. Moreover $\int\ell\,dQ=m$, while $\int\ell\,dQ'\ge\int d\,d(e_0,e_1)_\#Q'\ge m$ for every probability measure $Q'$ on $C([0,1],\Hn)$ with $(e_0)_\#Q'=\mu$ and $(e_1)_\#Q'=\nu$. Hence $Q$ minimises the average length under these constraints.

We show that $Q$-a.e.\ $\sigma$ is a reparametrisation of the unique geodesic between its endpoints. Let $\sigma\in\bigcup_k\mathcal S_k$ with $\ell(\sigma)=d(\sigma(0),\sigma(1))$. If $\ell(\sigma)=0$, then $\sigma$ is constant. If $\ell(\sigma)>0$, let $s(t)=\ell(\sigma)^{-1}\int_0^t|\dot\sigma|_H\,d\tau$. By \cref{lem:curves}(iii) this function is Lipschitz, non-decreasing and maps $[0,1]$ onto itself. If $s(t_1)=s(t_2)$, the curve $\sigma$ has length $0$ between $t_1$ and $t_2$, so that it is constant there. Hence $\sigma=\tilde\sigma\circ s$ for a curve $\tilde\sigma\in C([0,1],O)$, which by \cref{eq:arc} is $\ell(\sigma)$-Lipschitz with respect to $d$. By \cref{lem:curves}(i) and (iii) it is horizontal, $|\dot{\tilde\sigma}|_H\le\ell(\sigma)$ a.e., and
\[
    \int_0^1|\dot{\tilde\sigma}|_H\,dt=\ell(\tilde\sigma)=\ell(\sigma)=d(\sigma(0),\sigma(1)).
\]
Hence $\tilde\sigma$ has constant speed, and it is a geodesic from $\sigma(0)$ to $\sigma(1)$. Since $\gamma$ is the image of $Q$ under $(e_0,e_1)$, by \cref{lem:welldefined}(i) the geodesic between the endpoints of $\sigma$ is unique for $Q$-a.e.\ $\sigma$. Therefore $\tilde\sigma=\sigma_{\sigma(0),\sigma(1)}$, and $F_\phi(\sigma)=F_\phi(\sigma_{\sigma(0),\sigma(1)})$ by the invariance of $F_\phi$. The last equality holds also if $\sigma$ is constant. In particular $\sigma_{x,y}\in C([0,1],O)$ for $\gamma$-a.e.\ $(x,y)$, so that $F_\phi(\sigma_{x,y})$ is defined. Integrating with respect to $Q$ and using \cref{eq:vdensity} we obtain
\begin{equation}\label{eq:wQ}
    \int F_\phi\,dQ=\int F_\phi(\sigma_{x,y})\,d\gamma(x,y)=\int\phi\cdot d\w_\gamma\qquad\text{for every }\phi\in C_c(\Hn,H\Hn).
\end{equation}

\subsection*{Step 4: convergence of the vector measures}

We claim that
\begin{equation}\label{eq:claimF}
    \lim_i\int F_\phi\,dQ_{\eps_i}=\int F_\phi\,dQ\qquad\text{for every }\phi\in C_c(\Hn,H\Hn).
\end{equation}
This does not follow directly from $Q_{\eps_i}\weakto Q$, because in general $F_\phi$ is neither continuous nor bounded on $C([0,1],O)$. We first observe that the lengths are uniformly integrable:
\begin{equation}\label{eq:ui}
    \lim_{k\to\infty}\limsup_i\int_{\{\ell>k\}}\ell\,dQ_{\eps_i}=0 .
\end{equation}
Indeed, $\min\{\ell,k\}$ is lower semicontinuous and non-negative. By \cref{eq:chain}, $\int\ell\,dQ_{\eps_i}\to\int\ell\,dQ=m$. Since $(\ell-k)^+=\ell-\min\{\ell,k\}$, it follows that
\[
    \limsup_i\int(\ell-k)^+\,dQ_{\eps_i}=m-\liminf_i\int\min\{\ell,k\}\,dQ_{\eps_i}\le m-\int\min\{\ell,k\}\,dQ=\int(\ell-k)^+\,dQ ,
\]
and the last integral tends to $0$ as $k\to\infty$, because $\ell\in L^1(Q)$. Since $\ell\le2(\ell-k)^+$ where $\ell>2k$, \cref{eq:ui} follows.

Let $c=\|\phi\|_\infty$ and $k>0$. The function $F_\phi$ is continuous on the compact set $\mathcal S_k$, and there $|F_\phi|\le c\,\ell\le ck$. By Tietze's theorem there is a continuous function $\hat F_k$ on $C([0,1],O)$ which coincides with $F_\phi$ on $\mathcal S_k$ and satisfies $|\hat F_k|\le ck$. Let $\mathcal S_k^c$ be the complement of $\mathcal S_k$ in $C([0,1],O)$. As we have seen in Step 3, on $\mathcal S_k^c$ we have $\ell>k$ for $Q_{\eps_i}$-a.e.\ curve, so that
\[
    \int|F_\phi-\hat F_k|\,dQ_{\eps_i}\le\int_{\{\ell>k\}}c(\ell+k)\,dQ_{\eps_i}\le2c\int_{\{\ell>k\}}\ell\,dQ_{\eps_i} .
\]
As for $Q$, we have
\[
    \int|F_\phi-\hat F_k|\,dQ\le c\int_{\mathcal S_k^c}\ell\,dQ+c\,k\,Q(\mathcal S_k^c),
\]
and since $\mathcal S_k^c$ is open,
\[
    k\,Q(\mathcal S_k^c)\le\liminf_i k\,Q_{\eps_i}(\mathcal S_k^c)\le\liminf_i\int_{\{\ell>k\}}\ell\,dQ_{\eps_i} .
\]
For fixed $k$ the function $\hat F_k$ is continuous and bounded, so that $\int\hat F_k\,dQ_{\eps_i}\to\int\hat F_k\,dQ$ as $i\to\infty$. Combining these estimates we get
\[
    \limsup_i\Bigl|\int F_\phi\,dQ_{\eps_i}-\int F_\phi\,dQ\Bigr|\le3c\,\limsup_i\int_{\{\ell>k\}}\ell\,dQ_{\eps_i}+c\int_{\mathcal S_k^c}\ell\,dQ .
\]
The left-hand side does not depend on $k$. As $k\to\infty$ the first term on the right-hand side tends to $0$ by \cref{eq:ui}, and so does the second one, because $\ell\in L^1(Q)$ and $Q(\mathcal S_k^c)\to0$. This proves \cref{eq:claimF}.

We can now conclude. Since $\alpha_{\eps_i}\to1$, by \cref{eq:reg}, \cref{eq:Fphi}, \cref{eq:claimF} and \cref{eq:wQ} we have
\[
    \int\phi\cdot d\w=\lim_i\alpha_{\eps_i}\int\langle\phi,\w^{\eps_i}\rangle_H\,dx=\lim_i\int F_\phi\,dQ_{\eps_i}=\int F_\phi\,dQ=\int\phi\cdot d\w_\gamma
\]
for every $\phi\in C_c(\Hn,H\Hn)$, that is, $\w=\w_\gamma$. The plan $\gamma\in\Pi_1(\mu,\nu)$ depends on the solution $\w$, but by \cref{thm:B} the measure $\w_\gamma$ does not depend on $\gamma$. Hence \cref{eq:B} has only one solution, and \cref{thm:C} is proved. \qed

\section{Summability: proof of \texorpdfstring{\cref{thm:D}}{Theorem 1.4}}\label{sec:D}

In this section we prove \cref{thm:D}: \emph{Let $\mu,\nu$ be probability measures with compact support in $\Hn$ and with densities in $L^p$, for some $1\le p\le\infty$. Then, for every $\gamma\in\Pi_1(\mu,\nu)$, $a_\gamma\ll\cL$ and
\[
    \|a_\gamma\|_p\le 2^{\kappa-1}\,D\,\bigl(\|\mu\|_p+\|\nu\|_p\bigr),\qquad \kappa=(2n+3)\Bigl(1-\frac1p\Bigr),\quad D=\max_{\spt\mu\times\spt\nu}d .
\]}

\subsection*{Approximation of the secondary problem}

For $\eps>0$ let $c_\eps=d+\eps d^2$. The next lemma is the analogue of \cite[Proposition 7.1]{Ambrosio2}; for a different approximation in $\Hn$ see \cite[Lemma 5.2]{DePascale2}.

\begin{lemma}\label{lem:AP}
For $\eps>0$ let $\gamma_\eps$ minimise $\int c_\eps\,d\gamma'$ among all $\gamma'\in\Pi(\mu,\nu)$. Then every weak limit point of $\gamma_\eps$, as $\eps\to0$, belongs to $\Pi_2(\mu,\nu)$. In particular, if $\mu\ll\cL$, then $\gamma_\eps\weakto\gamma$, where $\gamma$ is the unique element of $\Pi_2(\mu,\nu)$.
\end{lemma}
\begin{proof}
A minimiser $\gamma_\eps$ exists, because $c_\eps$ is continuous; it need not be unique. Let $m$ be the minimum in \cref{eq:MK}. For every $\hat\gamma\in\Pi_1(\mu,\nu)$ we have
\[
    m+\eps\int d^2\,d\gamma_\eps\le\int c_\eps\,d\gamma_\eps\le\int c_\eps\,d\hat\gamma=m+\eps\int d^2\,d\hat\gamma .
\]
Hence $\int d^2\,d\gamma_\eps\le\int d^2\,d\hat\gamma$ for every $\eps$. Moreover $m\le\int d\,d\gamma_\eps\le m+\eps\int d^2\,d\hat\gamma$, so that $\int d\,d\gamma_\eps\to m$. Let $\eps_i\to0$ and $\gamma_{\eps_i}\weakto\gamma_0$. Then $\gamma_0\in\Pi(\mu,\nu)$. Since $d$ and $d^2$ are continuous and all the plans are concentrated on the compact set $\spt\mu\times\spt\nu$, we have $\int d\,d\gamma_0=m$, that is, $\gamma_0\in\Pi_1(\mu,\nu)$, and $\int d^2\,d\gamma_0\le\int d^2\,d\hat\gamma$ for every $\hat\gamma\in\Pi_1(\mu,\nu)$. Hence $\gamma_0\in\Pi_2(\mu,\nu)$.

Let now $\mu\ll\cL$. By \cref{thm:A} the set $\Pi_2(\mu,\nu)$ has only one element $\gamma$. Since $\Pi(\mu,\nu)$ is weakly compact, every sequence $\eps_i\to0$ has a subsequence along which $\gamma_{\eps_i}$ converges weakly, and by the first part the limit is $\gamma$. Hence $\gamma_\eps\weakto\gamma$ as $\eps\to0$.
\end{proof}

\subsection*{Interpolation estimates}

The next lemma is the counterpart in $\Hn$ of \cite[Lemma 4]{Santambrogio}. The absolute continuity and the case $p=\infty$ are \cite[Proposition 5.7]{DePascale2}, and the disjointness argument is that of \cite[Proposition 5.5]{DePascale2}. The estimates for the other exponents, as well as \cref{eq:interpG}, can also be deduced from the pointwise bound in \cite[Proposition 5.6]{DePascale2}; we include a direct proof. For the cost $d^2$, an estimate of the same kind is \cite[Theorem 1.2]{FigalliJuillet}.

\begin{lemma}\label{lem:discrete}
Let $\mu\in L^p$, $1\le p\le\infty$, let $\nu'$ be a probability measure concentrated on a finite set of distinct points $y_1,\ldots,y_k$, and let $\gamma'$ minimise $\int c_\eps\,d\gamma''$ on $\Pi(\mu,\nu')$, for some $\eps>0$. Then the geodesic $\sigma_{x,y}$ from $x$ to $y$ is unique for $\gamma'$-a.e.\ $(x,y)$. Let $\eta'$ be the image of $\gamma'$ under $(x,y)\mapsto\sigma_{x,y}$. For every $t\in[0,1)$ we have $(e_t)_\#\eta'\ll\cL$ and
\begin{equation}\label{eq:interp}
    \|(e_t)_\#\eta'\|_p\le(1-t)^{-\kappa}\|\mu\|_p,\qquad\kappa=(2n+3)\Bigl(1-\frac1p\Bigr),
\end{equation}
where $\kappa=2n+3$ if $p=\infty$. Moreover, if $G:[0,\infty)\to[0,\infty)$ is convex and $G(0)=0$, and $f$, $f'_t$ are the densities of $\mu$ and $(e_t)_\#\eta'$, then
\begin{equation}\label{eq:interpG}
    \int G\bigl((1-t)^{2n+3}f'_t\bigr)\,dx\le(1-t)^{2n+3}\int G(f)\,dx ,
\end{equation}
where the right-hand side may be $+\infty$.
\end{lemma}
\begin{proof}
Since $\mu\ll\cL$, the set $\bigcup_iL_{y_i}$ is $\mu$-negligible. Hence $\gamma'$ is concentrated on the union of the sets $(\Hn\setminus L_{y_i})\times\{y_i\}$, which are Borel and pairwise disjoint, and for $(x,y)$ in this union the geodesic $\sigma_{x,y}$ is unique. The map $(x,t)\mapsto\sigma_{x,y_i}(t)$ is continuous on $(\Hn\setminus L_{y_i})\times[0,1)$, by the formula for $T^t_{y_i}$ in \cref{sec:prelim}. It is continuous also at the points with $t=1$, because $d(\sigma_{x,y_i}(t),y_i)=(1-t)\,d(x,y_i)$ by \cref{lem:curves}(iv). Therefore $(x,y)\mapsto\sigma_{x,y}$ is a Borel map with values in $C([0,1],\Hn)$, and $\eta'$ is well defined.

For $t=0$ there is nothing to prove, because $(e_0)_\#\eta'=\mu$. Let $t\in(0,1)$ and
\[
    \Omega_i=\{x\in\Hn\setminus L_{y_i}:\ (x,y_i)\in\spt\gamma'\} .
\]

\emph{The sets $T^t_{y_i}(\Omega_i)$, $1\le i\le k$, are pairwise disjoint.} Assume that $z=T^t_{y_i}(x_i)=T^t_{y_j}(x_j)$ with $x_i\in\Omega_i$, $x_j\in\Omega_j$ and $i\neq j$. Let $l_i=d(x_i,y_i)>0$, $l_j=d(x_j,y_j)>0$, and $h(s)=s+\eps s^2$. Then $d(x_i,z)=t\,l_i$ and $d(z,y_i)=(1-t)\,l_i$, and the same holds for $j$. By the triangle inequality through $z$,
\begin{equation}\label{eq:tri}
    d(x_i,y_j)\le t\,l_i+(1-t)\,l_j,\qquad d(x_j,y_i)\le t\,l_j+(1-t)\,l_i .
\end{equation}
By \cite[Theorem 3.2]{Ambrosio2} the plan $\gamma'$, whose cost is finite, is concentrated on a $c_\eps$-cyclically monotone set. Since $c_\eps$ is continuous, the closure of this set is $c_\eps$-cyclically monotone too, and it contains $\spt\gamma'$. As $h$ is increasing and convex,
\[
    h(l_i)+h(l_j)\le h(d(x_i,y_j))+h(d(x_j,y_i))\le h(tl_i+(1-t)l_j)+h(tl_j+(1-t)l_i)\le h(l_i)+h(l_j).
\]
All the inequalities are therefore equalities. Since $h$ is strictly convex and $t\in(0,1)$, we have $l_i=l_j=:l$. Since $h$ is strictly increasing, equality holds in \cref{eq:tri}, so that $d(x_i,y_j)=l=d(x_i,z)+d(z,y_j)$.

Let $\sigma$ be the curve which coincides with $\sigma_{x_i,y_i}$ between $x_i$ and $z$, and with $\sigma_{x_j,y_j}$ between $z$ and $y_j$. It is horizontal, and its length is $tl+(1-t)l=l=d(x_i,y_j)$, so that it is minimising. Parametrised by arc length, $\sigma$ and $\sigma_{x_i,y_i}$ are defined on $[0,l]$, and they coincide on $[0,tl]$, where $tl>0$. By \cref{H1} they coincide on $[0,l]$, and $y_j=y_i$. This is a contradiction, because the points $y_1,\ldots,y_k$ are distinct.

\emph{Estimates.} The first marginal of $\gamma'\res(\Hn\times\{y_i\})$ is absolutely continuous, because it is bounded by $\mu$. Let $f_i$ be its density, so that $f=\sum_if_i$. If $(x,y_i)\in\spt\gamma'$ and $x\notin\Omega_i$, then $x\in L_{y_i}$, and $\leb{L_{y_i}}=0$. Hence $f_i=0$ a.e.\ outside $\Omega_i$, and we may choose $f_i$ Borel and equal to $0$ outside $\Omega_i$. Each $\Omega_i$ is the difference between a closed set and a line, hence it is Borel, and so is $T^t_{y_i}(\Omega_i)$, because $T^t_{y_i}$ is a homeomorphism onto an open set. Let $J_i$ be the absolute value of the Jacobian determinant of $T^t_{y_i}$. By \cref{H2} we have $J_i\ge(1-t)^{2n+3}$ on $\Hn\setminus L_{y_i}$. By the change of variables formula, $(e_t)_\#\eta'=\sum_i(T^t_{y_i})_\#(f_i\cL)$ is absolutely continuous. Its density $f'_t$ is given by $f'_t(T^t_{y_i}(x))=f_i(x)/J_i(x)$ for $x\in\Omega_i$, and by $0$ outside the disjoint sets $T^t_{y_i}(\Omega_i)$.

For $p<\infty$ we obtain
\[
    \int(f'_t)^p\,dx=\sum_i\int_{\Omega_i}f_i^p\,J_i^{1-p}\,dx\le(1-t)^{-(2n+3)(p-1)}\sum_i\int f_i^p\,dx\le(1-t)^{-\kappa p}\int f^p\,dx ,
\]
because $\sum_if_i^p\le(\sum_if_i)^p$. For $p=\infty$, \cref{eq:interp} holds because $f_i\le f\le\|\mu\|_\infty$ a.e., and because $T^t_{y_i}$ is smooth and maps negligible sets to negligible sets.

Finally, let $\tau=(1-t)^{2n+3}$, so that $\tau/J_i\le1$. Since $G$ is convex and $G(0)=0$, we have $G(\tau f_i/J_i)\le\frac\tau{J_i}G(f_i)$, and therefore
\[
    \int G(\tau f'_t)\,dx=\sum_i\int_{\Omega_i}G\Bigl(\frac{\tau f_i}{J_i}\Bigr)J_i\,dx\le\tau\sum_i\int G(f_i)\,dx\le\tau\int G(f)\,dx .
\]
The last inequality holds because $G(0)=0$ and $G$ is superadditive: if $a,b\ge0$ and $a+b>0$, by convexity $G(a)\le\frac a{a+b}G(a+b)$ and $G(b)\le\frac b{a+b}G(a+b)$.
\end{proof}

For compact sets $K_1,K_2\subset\Hn$ let $\Geo(K_1,K_2)$ be the set of the geodesics $\sigma:[0,1]\to\Hn$ with $\sigma(0)\in K_1$ and $\sigma(1)\in K_2$. It is a compact subset of $C([0,1],\Hn)$. Indeed, its elements are Lipschitz with respect to $d$ with the same constant $\max_{K_1\times K_2}d$, and they are contained in a fixed bounded set. By the Ascoli--Arzel\`a theorem every sequence in $\Geo(K_1,K_2)$ has a subsequence which converges uniformly, and the limit is a geodesic by \cref{lem:curves}(iv). Its endpoints belong to $K_1$ and $K_2$, which are closed.

For at least one $\gamma\in\Pi_1(\mu,\nu)$ the estimates of the next proposition are proved in \cite[Propositions 3.2 and 3.4]{circelli2023transport}. We prove them for the element of $\Pi_2(\mu,\nu)$, which is unique by \cref{thm:A}, and the proof is based on the costs $c_\eps$.

\begin{proposition}\label{prop:interp}
Let $\mu\in L^p$, $1\le p\le\infty$, let $\gamma$ be the unique element of $\Pi_2(\mu,\nu)$, and let $\gamma_t$ be the image of $\gamma$ under $(x,y)\mapsto\sigma_{x,y}(t)$, which is well defined by \cref{lem:welldefined}(i). Then, for every $t\in[0,1)$, $\gamma_t\ll\cL$ and
\begin{equation}\label{eq:limitinterp}
    \|\gamma_t\|_p\le(1-t)^{-\kappa}\|\mu\|_p .
\end{equation}
\end{proposition}
\begin{proof}
\emph{Step 1: $\eps$ fixed.} Let $K$ be the closed 1-neighbourhood of $\spt\nu$. For $k\ge1$ let $\zeta_k:\spt\nu\to K$ be a Borel map with finitely many values such that $d(\zeta_k(y),y)\le\frac1k$, and let $\nu_k=(\zeta_k)_\#\nu$, so that $\nu_k\weakto\nu$. The plans in $\Pi(\mu,\nu_k)$ are concentrated on the compact set $\spt\mu\times K$, on which $c_\eps$ is continuous. Hence there is a plan $\gamma_{\eps,k}$ which minimises $\int c_\eps\,d\gamma'$ on $\Pi(\mu,\nu_k)$. By \cref{lem:discrete} its image $\eta_{\eps,k}$ under $(x,y)\mapsto\sigma_{x,y}$ is well defined, and it is concentrated on the compact set $\Geo(\spt\mu,K)$. Hence there is a subsequence, which depends on $\eps$ and which we do not relabel, such that $\eta_{\eps,k}\weakto\eta_\eps$ as $k\to\infty$. Along this subsequence $\gamma_{\eps,k}=(e_0,e_1)_\#\eta_{\eps,k}$ converges weakly to $\gamma_\eps:=(e_0,e_1)_\#\eta_\eps$, and $\gamma_\eps\in\Pi(\mu,\nu)$.

The plan $\gamma_\eps$ minimises $\int c_\eps\,d\gamma'$ on $\Pi(\mu,\nu)$. Indeed, let $\hat\gamma\in\Pi(\mu,\nu)$ and let $\hat\gamma_k\in\Pi(\mu,\nu_k)$ be the image of $\hat\gamma$ under $(x,y)\mapsto(x,\zeta_k(y))$. Since $c_\eps$ is uniformly continuous on $\spt\mu\times K$, along the same subsequence
\[
    \int c_\eps\,d\gamma_\eps=\lim_k\int c_\eps\,d\gamma_{\eps,k}\le\lim_k\int c_\eps\,d\hat\gamma_k=\int c_\eps\,d\hat\gamma .
\]

\emph{Step 2: $\eps\to0$.} By \cref{lem:AP}, $\gamma_\eps\weakto\gamma$. The measures $\eta_\eps$ are concentrated on the compact set $\Geo(\spt\mu,K)$. Hence there is a sequence $\eps_i\to0$ such that $\eta_{\eps_i}\weakto\eta$, where $\eta$ is concentrated on $\Geo(\spt\mu,K)$ and $(e_0,e_1)_\#\eta=\gamma$. Let $\mathcal G$ be the set given by \cref{lem:welldefined}. Since $\gamma(\mathcal G)=1$, for $\eta$-a.e.\ $\sigma$ the pair $(\sigma(0),\sigma(1))$ belongs to $\mathcal G$, and $\sigma=\sigma_{\sigma(0),\sigma(1)}$, because there is only one geodesic between these points. The map $(x,y)\mapsto\sigma_{x,y}$ is continuous on $\mathcal G$. Hence
\[
    \int\Psi\,d\eta=\int\Psi(\sigma_{x,y})\,d\gamma(x,y)
\]
for every bounded continuous function $\Psi$ on $C([0,1],\Hn)$, that is, $\eta$ is the image of $\gamma$ under $(x,y)\mapsto\sigma_{x,y}$, and $(e_t)_\#\eta=\gamma_t$.

\emph{Step 3: estimates.} Let $t\in[0,1)$ be fixed. The map $e_t$ is continuous on $C([0,1],\Hn)$. Hence $(e_t)_\#\eta_{\eps,k}\weakto(e_t)_\#\eta_\eps$ as $k\to\infty$, and $(e_t)_\#\eta_{\eps_i}\weakto\gamma_t$ as $i\to\infty$. Let $p>1$ and $\frac1p+\frac1q=1$. By \cref{eq:interp} and H\"older's inequality
\[
    \Bigl|\int\psi\,d(e_t)_\#\eta_{\eps,k}\Bigr|\le(1-t)^{-\kappa}\|\mu\|_p\,\|\psi\|_q\qquad\text{for every }\psi\in C_c(\Hn).
\]
The right-hand side does not depend on $\eps$ and $k$. Therefore the inequality passes to the two limits, and it holds for $\gamma_t$. Since $q<\infty$, $C_c(\Hn)$ is dense in $L^q$, and by duality $\gamma_t\ll\cL$ and \cref{eq:limitinterp} holds.

Let $p=1$, let $f$ be the density of $\mu$, and let $\tau=(1-t)^{2n+3}$. We choose positive numbers $a_j\uparrow\infty$ such that $\int_{\{f>a_j\}}f\,dx\le2^{-j}$ for $j\ge1$, and we set $G(r)=\sum_{j\ge1}(r-a_j)^+$. For every $r$ this sum is finite. The function $G$ is convex and non-negative, $G(0)=0$, $G(r)/r\to\infty$ as $r\to\infty$, and $\int G(f)\,dx\le1$. Let $f_{\eps,k}$ be the density of $(e_t)_\#\eta_{\eps,k}$. By \cref{eq:interpG} we have $\int G(\tau f_{\eps,k})\,dx\le\tau$. We divide a Borel set $E$ into the parts where $\tau f_{\eps,k}\le R$ and where $\tau f_{\eps,k}>R$, and for every $R$ large enough we obtain
\[
    \int_Ef_{\eps,k}\,dx\le\frac{R\,\leb E}\tau+\sup_{r>R}\frac r{G(r)} .
\]
The last term tends to $0$ as $R\to\infty$. Hence for every $\omega>0$ there is $\omega'>0$, which does not depend on $\eps$ and $k$, such that $(e_t)_\#\eta_{\eps,k}(U)\le\omega$ for every open set $U$ with $\leb U<\omega'$. The measure of an open set is lower semicontinuous with respect to weak convergence. Therefore, for the same sets $U$, first $(e_t)_\#\eta_\eps(U)\le\omega$ and then $\gamma_t(U)\le\omega$. If $E$ is a Borel set with $\leb E=0$, for every $\omega>0$ there is an open set $U\supset E$ with $\leb U<\omega'$, so that $\gamma_t(E)\le\omega$. Hence $\gamma_t(E)=0$. This proves that $\gamma_t\ll\cL$. The estimate \cref{eq:limitinterp} with $p=1$ is trivial, because $\kappa=0$ and $\gamma_t$ is a probability measure.
\end{proof}

\subsection*{Proof of \texorpdfstring{\cref{thm:D}}{Theorem 1.4}}

We follow the proof of \cite[Theorem 5]{Santambrogio}. The estimates coming from the two marginals must hold for the same optimal plan, and here this is a consequence of \cref{thm:A}.

\begin{proof}[Proof of \cref{thm:D}]
By \cref{thm:A} the set $\Pi_2(\mu,\nu)$ has only one element, which we denote by $\gamma$, and by \cref{thm:B} it is enough to prove the claim for $\gamma$. By \cref{prop:interp},
\[
    \|\gamma_t\|_p\le(1-t)^{-\kappa}\|\mu\|_p\qquad\text{for }0\le t<1 .
\]
Let $\gamma^T$ be the transpose of $\gamma$. Since $d$ is symmetric, the transposition is a bijection from $\Pi_1(\mu,\nu)$ to $\Pi_1(\nu,\mu)$, and it does not change the integral of $d^2$. Hence $\gamma^T$ is the unique element of $\Pi_2(\nu,\mu)$. For $\gamma$-a.e.\ $(x,y)$ the curve $s\mapsto\sigma_{x,y}(1-s)$ is the unique geodesic from $y$ to $x$, so that the interpolations of $\gamma^T$ are the measures $(\gamma^T)_s=\gamma_{1-s}$. Since $\nu\in L^p$, we may apply \cref{prop:interp} to $(\nu,\mu)$ with $s=1-t$, and we obtain
\[
    \|\gamma_t\|_p\le t^{-\kappa}\|\nu\|_p\qquad\text{for }0<t\le1 .
\]

By \cref{lem:welldefined}(i) the map $(x,y,t)\mapsto\sigma_{x,y}(t)$ is continuous on $\mathcal G\times[0,1]$, where $\mathcal G$ is a Borel set with $\gamma(\mathcal G)=1$. Moreover $|\dot\sigma_{x,y}|_H=d(x,y)\le D$ for $\gamma$-a.e.\ $(x,y)$. By \cref{eq:density}, which holds also for bounded Borel functions, see \cref{lem:welldefined}(ii), and by Fubini's theorem,
\begin{equation}\label{eq:aint}
    \int\psi\,da_\gamma\le D\int_0^1\Bigl(\int\psi\,d\gamma_t\Bigr)dt\qquad\text{for every bounded Borel function }\psi\ge0 .
\end{equation}
If $\leb E=0$, then $\gamma_t(E)=0$ for every $t<1$, hence $a_\gamma(E)=0$. This proves that $a_\gamma\ll\cL$. If $p=1$, then $\kappa=0$ and $\|a_\gamma\|_1=a_\gamma(\Hn)=m\le D$, which is the claim.

Let $p>1$ and $\frac1p+\frac1q=1$. We use the first estimate for $t\le\frac12$ and the second one for $t\ge\frac12$. By \cref{eq:aint} and H\"older's inequality, for every non-negative $\psi\in C_c(\Hn)$,
\[
    \int\psi\,da_\gamma\le D\,\|\psi\|_q\Bigl(\int_0^{1/2}2^\kappa\|\mu\|_p\,dt+\int_{1/2}^12^\kappa\|\nu\|_p\,dt\Bigr)=2^{\kappa-1}D\bigl(\|\mu\|_p+\|\nu\|_p\bigr)\|\psi\|_q .
\]
For a general $\psi\in C_c(\Hn)$ we apply this to $|\psi|$. Since $q<\infty$, $C_c(\Hn)$ is dense in $L^q$, and the claim follows by duality.
\end{proof}

\begin{remark}\label{rem:onemarginal}
In \cref{thm:D} there is an assumption on both marginals. If we only have an assumption on $\mu$, and $\nu$ is any probability measure with compact support, the same proof gives a weaker result. Let $\kappa$ and $D$ be as in \cref{thm:D}.
\begin{enumerate}[label=(\roman*)]
\item If $\mu\ll\cL$, then $a_\gamma\ll\cL$ for every $\gamma\in\Pi_1(\mu,\nu)$.
\item If $\mu\in L^p$ with $1\le p<\frac{2n+3}{2n+2}$, then $\kappa<1$ and
\[
    \|a_\gamma\|_p\le\frac D{1-\kappa}\,\|\mu\|_p\qquad\text{for every }\gamma\in\Pi_1(\mu,\nu).
\]
\end{enumerate}
By \cref{thm:B} it is enough to consider the unique element $\gamma$ of $\Pi_2(\mu,\nu)$. The inequality \cref{eq:aint} holds, because its proof does not use the assumption on $\nu$, and by \cref{prop:interp} we have $\gamma_t\ll\cL$ for every $t\in[0,1)$. This gives (i), as in the proof of \cref{thm:D}. In that proof the estimate $\|\gamma_t\|_p\le(1-t)^{-\kappa}\|\mu\|_p$ was used only for $t\le\frac12$, and for $t\ge\frac12$ it was replaced by the one which comes from $\nu$. Now only the first estimate is available, and we use it for every $t\in[0,1)$. We obtain (ii), because $\int_0^1(1-t)^{-\kappa}\,dt=\frac1{1-\kappa}$ if $\kappa<1$. By symmetry, the same holds if the assumption is on $\nu$ instead of $\mu$. In \cite[Theorem 3.3 and Proposition 3.5]{circelli2023transport} the absolute continuity and the summability of $a_\gamma$ are proved for at least one optimal plan.
\end{remark}

\subsection*{Stability of the optimal maps}

If $\mu\ll\cL$, then for every $\eps>0$ there is exactly one optimal map between $\mu$ and $\nu$ for the cost $d+\eps d^2$, up to $\mu$-negligible sets, by \cite[Theorems 2.1 and 5.3]{CavallettiHuesmann}; the assumptions of these theorems are checked in the proof below. The next corollary is the counterpart in $\Hn$ of \cite[Theorem 7.1(ii)]{Ambrosio2}, and we follow the same proof.

\begin{corollary}[Stability]\label{cor:stability}
Let $\mu\ll\cL$, let $T$ be the map of \cref{thm:A}, and for $\eps>0$ let $T_\eps$ be the optimal map between $\mu$ and $\nu$ for the cost $d+\eps d^2$. Then $T_\eps\to T$ in $\mu$-measure as $\eps\to0$.
\end{corollary}
\begin{proof}
Let $h(s)=s+\eps s^2$, so that $c_\eps=h(d)$. The function $h$ is strictly convex and increasing on $[0,\infty)$. We check the assumptions of \cite[Theorems 2.1 and 5.3]{CavallettiHuesmann}. The closed balls of $\Hn$ are compact, so that $\Hn$ is proper, complete and separable. The reference measure is $\cL$, which is finite on compact sets and has support $\Hn$. By \cref{lem:curves}(iv) the geodesics of $\Hn$ are the curves $\sigma$ such that $d(\sigma(s),\sigma(t))=|s-t|\,d(\sigma(0),\sigma(1))$ for every $s,t\in[0,1]$, which is the sense in which geodesics are used in \cite{CavallettiHuesmann}, and $\Hn$ is non-branching by \cref{H1}. Let $A\subset\Hn$ be compact, $y\in\Hn$ and $t\in[0,\frac12]$. The set of the points $\sigma(t)$, where $\sigma$ is a geodesic from a point of $A$ to $y$, is compact, because it is the image under the continuous map $e_t$ of the set $\Geo(A,\{y\})$, which is compact, as we have seen before \cref{prop:interp}. Since $\leb{L_y}=0$, \cref{H2} shows that the measure of this set of points is at least $(1-t)^{2n+3}\leb A$. This gives \cite[Assumption 1]{CavallettiHuesmann} for every compact set: in the notation used there we take $\delta=\frac12$, $f(t)=(1-t)^{2n+3}$ for $t\le\frac12$ and $f(t)=1$ for $t>\frac12$, so that $f$ has values in $(0,1]$ and $f(t)\to1$ as $t\to0$. Finally $\mu\ll\cL$, and the cost is finite because the supports are compact. A plan which minimises $\int c_\eps\,d\gamma'$ on $\Pi(\mu,\nu)$ exists, because $c_\eps$ is continuous. By \cite[Theorem 5.3]{CavallettiHuesmann} every such plan is induced by a map. This map is then optimal also among the maps, and by \cite[Theorem 2.1]{CavallettiHuesmann} it is unique up to $\mu$-negligible sets. Hence there is exactly one minimising plan, and it is induced by a map $T_\eps$, which is unique up to $\mu$-negligible sets. We fix Borel representatives of $T$ and of $T_\eps$.

Let $\gamma_\eps=(\mathrm{id}\times T_\eps)_\#\mu$ and $\gamma=(\mathrm{id}\times T)_\#\mu$. The plan $\gamma_\eps$ minimises $\int c_\eps\,d\gamma'$ on $\Pi(\mu,\nu)$, and $\gamma$ is the unique element of $\Pi_2(\mu,\nu)$. By \cref{lem:AP}, $\gamma_\eps\weakto\gamma$. Let $\delta>0$. By Lusin's theorem there is a compact set $K$ with $\mu(\Hn\setminus K)<\delta$ such that $T|_K$ is continuous. The set $C=\{(x,y):x\in K,\ d(T(x),y)\ge\delta\}$ is closed, because $K$ is compact and $T|_K$ is continuous, and $\gamma(C)=0$, because $y=T(x)$ for $\gamma$-a.e.\ $(x,y)$. Hence
\[
    \limsup_{\eps\to0}\mu(\{d(T_\eps,T)\ge\delta\})\le\delta+\limsup_{\eps\to0}\gamma_\eps(C)\le\delta+\gamma(C)=\delta .
\]
If $r>0$ is fixed, for every $\delta\in(0,r]$ we obtain $\limsup_{\eps\to0}\mu(\{d(T_\eps,T)\ge r\})\le\delta$. Since $\delta$ is arbitrary, the limit is $0$.
\end{proof}

\bigskip
\noindent\textbf{Use of AI tools.} The statements, the proofs and the text of this paper were developed and drafted with substantial use of Claude (Anthropic), under the direction of the author.

\phantomsection
\addcontentsline{toc}{section}{References}
\bibliographystyle{plain}
\bibliography{references}

\end{document}